\documentclass[11pt]{amsart}
\usepackage[a4paper,total={6.5in,9.95in}]{geometry}
\usepackage{amsmath,amssymb,amsthm,booktabs,graphicx,tikz,microtype}
\usepackage[hidelinks]{hyperref}
\hypersetup{pdftitle={Bicolored arrangements of pseudolines without a bichromatic triangle},
  pdfauthor={Krishnendu Bhowmick}}
\definecolor{redline}{HTML}{B23930}
\definecolor{blueline}{HTML}{215993}
\title[Bicolored arrangements of pseudolines]{Bicolored arrangements of pseudolines\\ without a bichromatic triangle}
\author{Krishnendu Bhowmick}
\address{TU Chemnitz, Germany}
\email{krish.combi@gmail.com}

\begin{document}
\begin{abstract}
We disprove the bichromatic triangle conjecture for simple
arrangements of pseudolines in both the projective and Euclidean
planes. Our projective example has nine red and twenty-seven blue
pseudolines. Our Euclidean example has six red and fourteen blue
pseudolines, attaining the minimum possible size of the smaller
color class in the Euclidean plane.
\end{abstract}
\maketitle
\vspace{-1.2em}

\section{Introduction}

A pseudoline in the Euclidean plane is a properly embedded copy of
\(\mathbb R\). In the real projective plane it is a noncontractible
simple closed curve. In a \emph{simple arrangement} any two pseudolines
meet exactly once and cross there, and no three are concurrent.
A \emph{triangle} is a face bounded by three edges. In the Euclidean plane the face must be bounded.

A simple arrangement of \(n\geq 3\) pseudolines has at least \(n\)
triangles in the projective plane by Levi~\cite{Levi}, and at least
\(n-2\) in the Euclidean plane by Felsner and Kriegel~\cite{FK}.
The latter bound for straight lines follows from Shannon~\cite{Shannon}.
Suppose we color the pseudolines red and blue, using both colors.
Must there be a \emph{bichromatic triangle}, that is, a triangle
with sides of both colors?

Bj\"orner, Las Vergnas, Sturmfels, White and Ziegler~\cite[Exercise~6.27]{OM}
asked this question in the projective plane. Equivalently, must the
incidence graph of triangles and their supporting pseudolines be
connected~\cite[Exercise~6.11]{OM}? Alves Radtke, Keszegh and
Lauff~\cite[Conjectures~1 and~2]{RKL} stated the Euclidean version.
We give counterexamples in both planes. In our projective example
no two triangles share a vertex, as in the reduction of
Roch~\cite[Corollary~2.22]{Roch}.

For straight lines in the Euclidean plane the answer is yes. We recall
two proofs. Choose the vertical direction so that no line is vertical
and no two crossings are vertically aligned.

\noindent\emph{The translation argument.}
Following Felsner, Pilz and Schnider~\cite[Section~1]{FPS}, suppose
two red lines meet above a blue line, interchanging the colors and
reversing the vertical direction if necessary. Translate all red lines
downwards until the first triple crossing. A fourth line there would
mean that a red crossing and a blue crossing were originally vertically
aligned. Just before this event the three lines bound a small
bichromatic triangle. The order of crossings on each line has not yet
changed, so the same three lines bound a face in the original arrangement.

\noindent\emph{The distance argument.}
We adapt the argument of Felsner and Sp\"onemann~\cite[proof of
Theorem~5.8]{Spoenemann}, inspired by Kelly's proof of the
Sylvester--Gallai theorem~\cite[p.~28]{Coxeter}.
Among all pairs \((P,\ell)\) in which \(P\) is a crossing of two
lines of one color and \(\ell\) is a line of the other color, choose
one minimizing the vertical distance \(d\). Say the red lines through \(P\) meet the blue line
\(\ell\) at \(A\) and \(B\). Let \(H\) be the vertical projection of
\(P\) onto \(\ell\). A red line cutting the open segment \(PA\) gives
a red crossing closer to \(\ell\). A blue line cutting it must leave
the triangle \(PAH\) through \(PH\) or \(AH\), missing \(H\) by our choice of
direction. In the first case its vertical distance from \(P\) is
less than \(d\). In the second it meets \(\ell\) at a blue crossing
whose vertical distance from the red line \(PA\) is less than \(d\).
Both contradict minimality. Similarly no line cuts \(PB\).
Thus \(PAB\) is a face.

Felsner, Pilz and Schnider~\cite[Theorem~2.8]{FPS} extended the
translation argument to approaching pseudolines. Felsner also proved
that a bichromatic triangle exists if the two colors form separate
blocks at the left of a wiring diagram~\cite[p.~4]{RKL}
(see also~\cite[Theorem~2]{AR}). For arbitrary Euclidean pseudolines, Alves Radtke,
Keszegh and Lauff~\cite[Theorems~2 and~4]{RKL} proved the existence
of a bichromatic triangle or quadrilateral. If one color class has at
most five members, a bichromatic triangle is guaranteed (implicit
in~\cite{Flip}). Section~\ref{sec:euclidean} shows that five is best possible.

\clearpage
\section{A counterexample in the Euclidean plane}\label{sec:euclidean}

We use a wiring diagram~\cite{Goodman}. For background, see
Felsner~\cite[Section~6.2]{Felsner} and Felsner and
Goodman~\cite[Section~5.2]{FG}. Label the wires \(1,\ldots,20\)
from top to bottom on the left. Color wires \(1,2,10,11,15,20\)
red and the remaining wires blue.

Read the \(190\) entries from left to right, row by row. At each
entry \(i\), cross the wires currently in \emph{positions} \(i\) and
\(i+1\) from the top. Each wire keeps its label and color. Extend
the wires horizontally at both ends.

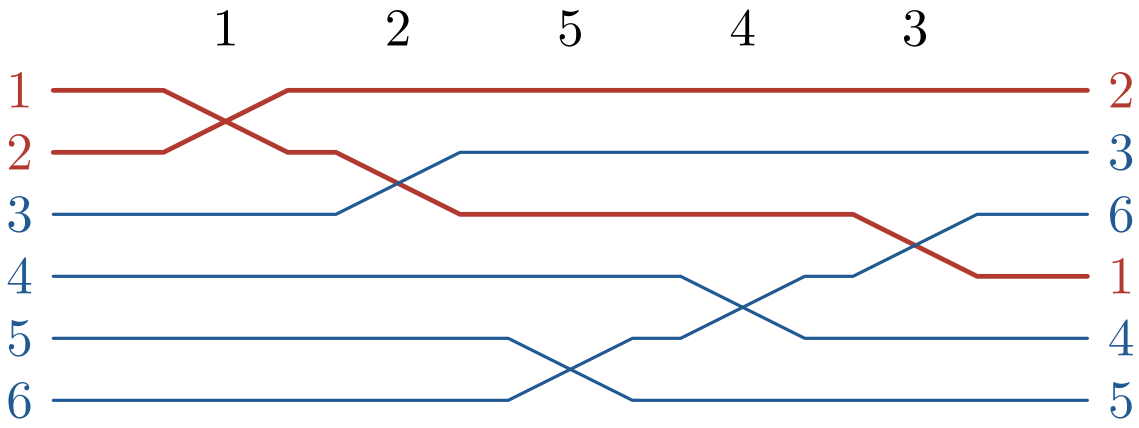
\begin{center}
\begin{minipage}[c]{.50\linewidth}
\centering
\begin{tikzpicture}[x=11.4mm,y=-4.1mm,line join=round,line cap=round,
  every node/.style={font=\small}]
  \foreach \k/\i in {1/1,2/2,3/5,4/4,5/3}{
    \node at (\k,0) {\(\i\)};
  }
  \draw[redline,line width=.9pt] (0,1)--(.64,1)--(1.36,2)--(1.64,2)--(2.36,3)--(4.64,3)--(5.36,4)--(6,4);
  \draw[redline,line width=.9pt] (0,2)--(.64,2)--(1.36,1)--(6,1);
  \draw[blueline,line width=.6pt] (0,3)--(1.64,3)--(2.36,2)--(6,2);
  \draw[blueline,line width=.6pt] (0,4)--(3.64,4)--(4.36,5)--(6,5);
  \draw[blueline,line width=.6pt] (0,5)--(2.64,5)--(3.36,6)--(6,6);
  \draw[blueline,line width=.6pt] (0,6)--(2.64,6)--(3.36,5)--(3.64,5)--(4.36,4)--(4.64,4)--(5.36,3)--(6,3);
  \foreach \a/\b/\col in {1/4/redline,2/1/redline,3/2/blueline,4/5/blueline,5/6/blueline,6/3/blueline}{
    \node[left,text=\col] at (0,\a) {\(\a\)};
    \node[right,text=\col] at (6,\b) {\(\a\)};
  }
\end{tikzpicture}
\end{minipage}\hfill
\begin{minipage}[c]{.46\linewidth}
\raggedright
The first five entries are \(1,2,5,4,3\).
After the first crossing, wire \(1\) is in
second position. Thus the entry \(2\)
crosses wires \(1\) and \(3\). The next
three entries move wire \(6\) past wires
\(5,4,1\), in that order.
\end{minipage}
\end{center}

\begin{center}
\small
\setlength{\tabcolsep}{4.2pt}
\begin{tabular}{@{}r@{\quad}*{19}{r}@{}}
\toprule
Steps & \multicolumn{19}{c}{Position of the upper wire just before each crossing}\\
\midrule
1--19 &  1 &  2 &  5 &  4 &  3 &  6 &  5 &  4 &  7 & 11 & 10 &  9 &  8 &  7 &  6 &  5 &  9 &  8 &  7\\
20--38 &  6 & 10 &  9 &  8 &  7 & 11 & 10 &  9 &  8 &  7 &  6 & 12 & 11 & 10 &  9 &  8 &  7 & 13 & 12\\
39--57 & 11 & 10 &  9 &  8 &  7 &  6 &  5 &  4 &  3 &  2 &  1 &  3 &  2 &  4 &  5 &  6 &  7 &  8 &  9\\
58--76 & 12 & 11 & 10 & 15 & 14 & 13 & 12 & 11 & 14 & 13 & 12 & 15 & 16 & 17 & 16 & 15 & 14 & 13 & 12\\
77--95 & 11 & 10 &  9 &  8 &  7 &  6 &  5 &  4 &  3 &  5 &  4 &  6 &  5 & 19 & 18 & 17 & 16 & 15 & 14\\
96--114 & 13 & 12 & 11 & 10 &  9 &  8 &  7 &  6 &  5 &  4 &  3 &  2 &  1 & 16 & 15 & 14 & 17 & 16 & 15\\
115--133 & 18 & 17 & 19 & 18 & 17 & 16 & 15 & 14 & 13 & 12 & 11 & 10 &  9 &  8 &  7 &  6 &  5 &  4 &  3\\
134--152 &  2 &  4 &  3 &  9 &  8 &  7 &  6 &  5 &  6 &  7 & 10 &  9 &  8 & 11 & 12 & 13 & 12 & 11 & 10\\
153--171 &  9 & 14 & 13 & 12 & 11 & 10 & 12 & 11 & 13 & 12 & 14 & 13 & 15 & 14 & 13 & 12 & 11 & 10 &  9\\
172--190 &  8 &  7 &  6 &  5 &  4 &  9 &  8 &  7 &  6 &  5 & 10 &  9 &  8 &  7 &  6 & 11 & 16 & 17 & 18\\
\bottomrule
\end{tabular}
\end{center}

\begin{figure}[!ht]
\centering
\resizebox{\linewidth}{!}{%
\begin{tikzpicture}[x=1.96mm,y=-3.76mm,line join=round,line cap=round]
\fill[blueline!32] (19,3.5)--(19.48,3)--(19.52,3)--(20,2.5)--(20.48,3)--(20.52,3)--(21,3.5)--(20.52,4)--(19.48,4)--cycle;
\fill[blueline!32] (50,4.5)--(50.48,4)--(50.52,4)--(51,3.5)--(51.48,4)--(51.52,4)--(52,4.5)--(51.52,5)--(50.48,5)--cycle;
\fill[blueline!32] (40,5.5)--(40.48,5)--(40.52,5)--(41,4.5)--(41.48,5)--(41.52,5)--(42,5.5)--(41.52,6)--(40.48,6)--cycle;
\fill[redline!50] (44,5.5)--(44.48,5)--(45.52,5)--(46,5.5)--(45.52,6)--(45.48,6)--(45,6.5)--(44.52,6)--(44.48,6)--cycle;
\fill[blueline!32] (51,6.5)--(51.48,6)--(52.52,6)--(53,5.5)--(53.48,6)--(53.52,6)--(54,6.5)--(53.52,7)--(51.48,7)--cycle;
\fill[blueline!32] (3,7.5)--(3.48,7)--(4.52,7)--(5,7.5)--(4.52,8)--(4.48,8)--(4,8.5)--(3.52,8)--(3.48,8)--cycle;
\fill[redline!50] (9,7.5)--(9.48,7)--(10.52,7)--(11,7.5)--(10.52,8)--(10.48,8)--(10,8.5)--(9.52,8)--(9.48,8)--cycle;
\fill[blueline!32] (13,7.5)--(13.48,7)--(14.52,7)--(15,7.5)--(14.52,8)--(14.48,8)--(14,8.5)--(13.52,8)--(13.48,8)--cycle;
\fill[blueline!32] (3,9.5)--(3.48,9)--(3.52,9)--(4,8.5)--(4.48,9)--(4.52,9)--(5,9.5)--(4.52,10)--(3.48,10)--cycle;
\fill[blueline!32] (45,9.5)--(45.48,9)--(45.52,9)--(46,8.5)--(46.48,9)--(47.52,9)--(48,9.5)--(47.52,10)--(45.48,10)--cycle;
\fill[blueline!32] (67,9.5)--(67.48,9)--(67.52,9)--(68,8.5)--(68.48,9)--(68.52,9)--(69,9.5)--(68.52,10)--(67.48,10)--cycle;
\fill[blueline!32] (10,12.5)--(10.48,12)--(10.52,12)--(11,11.5)--(11.48,12)--(16.52,12)--(17,12.5)--(16.52,13)--(10.48,13)--cycle;
\fill[blueline!32] (30,12.5)--(30.48,12)--(32.52,12)--(33,12.5)--(32.52,13)--(31.48,13)--(31,13.5)--(30.52,13)--(30.48,13)--cycle;
\fill[blueline!32] (51,12.5)--(51.48,12)--(52.52,12)--(53,12.5)--(52.52,13)--(52.48,13)--(52,13.5)--(51.52,13)--(51.48,13)--cycle;
\fill[redline!50] (55,12.5)--(55.48,12)--(55.52,12)--(56,11.5)--(56.48,12)--(56.52,12)--(57,12.5)--(56.52,13)--(55.48,13)--cycle;
\fill[blueline!32] (61,13.5)--(61.48,13)--(62.52,13)--(63,13.5)--(62.52,14)--(62.48,14)--(62,14.5)--(61.52,14)--(61.48,14)--cycle;
\fill[blueline!32] (16,14.5)--(16.48,14)--(17.52,14)--(18,13.5)--(18.48,14)--(18.52,14)--(19,14.5)--(18.52,15)--(16.48,15)--cycle;
\fill[blueline!32] (36,15.5)--(36.48,15)--(38.52,15)--(39,15.5)--(38.52,16)--(38.48,16)--(38,16.5)--(37.52,16)--(36.48,16)--cycle;
\fill[blueline!32] (21,16.5)--(21.48,16)--(22.52,16)--(23,16.5)--(22.52,17)--(22.48,17)--(22,17.5)--(21.52,17)--(21.48,17)--cycle;
\fill[redline!50] (25,16.5)--(25.48,16)--(25.52,16)--(26,15.5)--(26.48,16)--(26.52,16)--(27,16.5)--(26.52,17)--(25.48,17)--cycle;
\fill[blueline!32] (35,17.5)--(35.48,17)--(36.52,17)--(37,17.5)--(36.52,18)--(36.48,18)--(36,18.5)--(35.52,18)--(35.48,18)--cycle;
\draw[redline,line width=0.78pt] (0,1)--(1.52,1)--(2.48,2)--(2.52,2)--(3.48,3)--(3.52,3)--(4.48,4)--(4.52,4)--(5.48,5)--(6.52,5)--(7.48,6)--(7.52,6)--(8.48,7)--(8.52,7)--(9.48,8)--(9.52,8)--(10.48,9)--(10.52,9)--(11.48,10)--(11.52,10)--(12.48,11)--(19.52,11)--(20.48,12)--(20.52,12)--(21.48,13)--(21.52,13)--(22.48,14)--(24.52,14)--(25.48,15)--(25.52,15)--(26.48,16)--(26.52,16)--(27.48,17)--(27.52,17)--(28.48,18)--(28.52,18)--(29.48,19)--(29.52,19)--(30.48,20)--(75,20);
\node[left,inner sep=1.8pt,font=\scriptsize\sffamily,text=redline] at (0,1) {1};
\node[right,inner sep=1.8pt,font=\scriptsize\sffamily,text=redline] at (75,20) {1};
\draw[redline,line width=0.78pt] (0,2)--(1.52,2)--(2.48,1)--(30.52,1)--(31.48,2)--(31.52,2)--(32.48,3)--(41.52,3)--(42.48,4)--(42.52,4)--(43.48,5)--(43.52,5)--(44.48,6)--(44.52,6)--(45.48,7)--(46.52,7)--(47.48,8)--(48.52,8)--(49.48,9)--(51.52,9)--(52.48,10)--(54.52,10)--(55.48,11)--(55.52,11)--(56.48,12)--(56.52,12)--(57.48,13)--(57.52,13)--(58.48,14)--(58.52,14)--(59.48,15)--(59.52,15)--(60.48,16)--(65.52,16)--(66.48,17)--(66.52,17)--(67.48,18)--(67.52,18)--(68.48,19)--(75,19);
\node[left,inner sep=1.8pt,font=\scriptsize\sffamily,text=redline] at (0,2) {2};
\node[right,inner sep=1.8pt,font=\scriptsize\sffamily,text=redline] at (75,19) {2};
\draw[blueline,line width=0.55pt] (0,3)--(2.52,3)--(3.48,2)--(19.52,2)--(20.48,3)--(20.52,3)--(21.48,4)--(21.52,4)--(22.48,5)--(22.52,5)--(23.48,6)--(23.52,6)--(24.48,7)--(24.52,7)--(25.48,8)--(25.52,8)--(26.48,9)--(26.52,9)--(27.48,10)--(27.52,10)--(28.48,11)--(28.52,11)--(29.48,12)--(29.52,12)--(30.48,13)--(30.52,13)--(31.48,14)--(31.52,14)--(32.48,15)--(32.52,15)--(33.48,16)--(33.52,16)--(34.48,17)--(34.52,17)--(35.48,18)--(35.52,18)--(36.48,19)--(67.52,19)--(68.48,18)--(75,18);
\node[left,inner sep=1.8pt,font=\scriptsize\sffamily,text=blueline] at (0,3) {3};
\node[right,inner sep=1.8pt,font=\scriptsize\sffamily,text=blueline] at (75,18) {3};
\draw[blueline,line width=0.55pt] (0,4)--(2.52,4)--(3.48,5)--(3.52,5)--(4.48,6)--(5.52,6)--(6.48,7)--(6.52,7)--(7.48,8)--(7.52,8)--(8.48,9)--(8.52,9)--(9.48,10)--(9.52,10)--(10.48,11)--(10.52,11)--(11.48,12)--(16.52,12)--(17.48,13)--(17.52,13)--(18.48,14)--(18.52,14)--(19.48,15)--(19.52,15)--(20.48,16)--(20.52,16)--(21.48,17)--(21.52,17)--(22.48,18)--(22.52,18)--(23.48,19)--(28.52,19)--(29.48,18)--(34.52,18)--(35.48,17)--(36.52,17)--(37.48,18)--(66.52,18)--(67.48,17)--(75,17);
\node[left,inner sep=1.8pt,font=\scriptsize\sffamily,text=blueline] at (0,4) {4};
\node[right,inner sep=1.8pt,font=\scriptsize\sffamily,text=blueline] at (75,17) {4};
\draw[blueline,line width=0.55pt] (0,5)--(0.52,5)--(1.48,6)--(1.52,6)--(2.48,7)--(2.52,7)--(3.48,8)--(3.52,8)--(4.48,9)--(4.52,9)--(5.48,10)--(5.52,10)--(6.48,11)--(6.52,11)--(7.48,12)--(7.52,12)--(8.48,13)--(8.52,13)--(9.48,14)--(15.52,14)--(16.48,15)--(18.52,15)--(19.48,14)--(21.52,14)--(22.48,13)--(29.52,13)--(30.48,12)--(32.52,12)--(33.48,13)--(33.52,13)--(34.48,14)--(34.52,14)--(35.48,15)--(35.52,15)--(36.48,16)--(37.52,16)--(38.48,17)--(65.52,17)--(66.48,16)--(75,16);
\node[left,inner sep=1.8pt,font=\scriptsize\sffamily,text=blueline] at (0,5) {5};
\node[right,inner sep=1.8pt,font=\scriptsize\sffamily,text=blueline] at (75,16) {5};
\draw[blueline,line width=0.55pt] (0,6)--(0.52,6)--(1.48,5)--(2.52,5)--(3.48,4)--(3.52,4)--(4.48,3)--(18.52,3)--(19.48,4)--(20.52,4)--(21.48,3)--(31.52,3)--(32.48,2)--(48.52,2)--(49.48,3)--(50.52,3)--(51.48,4)--(51.52,4)--(52.48,5)--(52.52,5)--(53.48,6)--(53.52,6)--(54.48,7)--(54.52,7)--(55.48,8)--(55.52,8)--(56.48,9)--(56.52,9)--(57.48,10)--(57.52,10)--(58.48,11)--(58.52,11)--(59.48,12)--(59.52,12)--(60.48,13)--(60.52,13)--(61.48,14)--(61.52,14)--(62.48,15)--(75,15);
\node[left,inner sep=1.8pt,font=\scriptsize\sffamily,text=blueline] at (0,6) {6};
\node[right,inner sep=1.8pt,font=\scriptsize\sffamily,text=blueline] at (75,15) {6};
\draw[blueline,line width=0.55pt] (0,7)--(1.52,7)--(2.48,6)--(3.52,6)--(4.48,5)--(4.52,5)--(5.48,4)--(17.52,4)--(18.48,5)--(21.52,5)--(22.48,4)--(40.52,4)--(41.48,5)--(41.52,5)--(42.48,6)--(42.52,6)--(43.48,7)--(43.52,7)--(44.48,8)--(45.52,8)--(46.48,9)--(47.52,9)--(48.48,10)--(48.52,10)--(49.48,11)--(49.52,11)--(50.48,12)--(50.52,12)--(51.48,13)--(51.52,13)--(52.48,14)--(52.52,14)--(53.48,15)--(58.52,15)--(59.48,14)--(60.52,14)--(61.48,13)--(62.52,13)--(63.48,14)--(75,14);
\node[left,inner sep=1.8pt,font=\scriptsize\sffamily,text=blueline] at (0,7) {7};
\node[right,inner sep=1.8pt,font=\scriptsize\sffamily,text=blueline] at (75,14) {7};
\draw[blueline,line width=0.55pt] (0,8)--(2.52,8)--(3.48,7)--(4.52,7)--(5.48,8)--(5.52,8)--(6.48,9)--(6.52,9)--(7.48,10)--(7.52,10)--(8.48,11)--(8.52,11)--(9.48,12)--(9.52,12)--(10.48,13)--(16.52,13)--(17.48,12)--(19.52,12)--(20.48,11)--(27.52,11)--(28.48,10)--(34.52,10)--(35.48,11)--(37.52,11)--(38.48,12)--(41.52,12)--(42.48,13)--(50.52,13)--(51.48,12)--(52.52,12)--(53.48,13)--(53.52,13)--(54.48,14)--(57.52,14)--(58.48,13)--(59.52,13)--(60.48,12)--(63.52,12)--(64.48,13)--(75,13);
\node[left,inner sep=1.8pt,font=\scriptsize\sffamily,text=blueline] at (0,8) {8};
\node[right,inner sep=1.8pt,font=\scriptsize\sffamily,text=blueline] at (75,13) {8};
\draw[blueline,line width=0.55pt] (0,9)--(2.52,9)--(3.48,10)--(4.52,10)--(5.48,9)--(5.52,9)--(6.48,8)--(6.52,8)--(7.48,7)--(7.52,7)--(8.48,6)--(11.52,6)--(12.48,7)--(12.52,7)--(13.48,8)--(13.52,8)--(14.48,9)--(25.52,9)--(26.48,8)--(36.52,8)--(37.48,9)--(39.52,9)--(40.48,10)--(43.52,10)--(44.48,11)--(48.52,11)--(49.48,10)--(51.52,10)--(52.48,9)--(55.52,9)--(56.48,8)--(67.52,8)--(68.48,9)--(68.52,9)--(69.48,10)--(69.52,10)--(70.48,11)--(72.02,11)--(72.98,12)--(75,12);
\node[left,inner sep=1.8pt,font=\scriptsize\sffamily,text=blueline] at (0,9) {9};
\node[right,inner sep=1.8pt,font=\scriptsize\sffamily,text=blueline] at (75,12) {9};
\draw[redline,line width=0.78pt] (0,10)--(1.52,10)--(2.48,11)--(5.52,11)--(6.48,10)--(6.52,10)--(7.48,9)--(7.52,9)--(8.48,8)--(8.52,8)--(9.48,7)--(10.52,7)--(11.48,8)--(11.52,8)--(12.48,9)--(12.52,9)--(13.48,10)--(26.52,10)--(27.48,9)--(35.52,9)--(36.48,10)--(38.52,10)--(39.48,11)--(42.52,11)--(43.48,12)--(49.52,12)--(50.48,11)--(53.52,11)--(54.48,12)--(54.52,12)--(55.48,13)--(56.52,13)--(57.48,12)--(58.52,12)--(59.48,11)--(64.52,11)--(65.48,12)--(72.02,12)--(72.98,11)--(75,11);
\node[left,inner sep=1.8pt,font=\scriptsize\sffamily,text=redline] at (0,10) {10};
\node[right,inner sep=1.8pt,font=\scriptsize\sffamily,text=redline] at (75,11) {10};
\draw[redline,line width=0.78pt] (0,11)--(0.52,11)--(1.48,12)--(6.52,12)--(7.48,11)--(7.52,11)--(8.48,10)--(8.52,10)--(9.48,9)--(9.52,9)--(10.48,8)--(10.52,8)--(11.48,7)--(11.52,7)--(12.48,6)--(15.52,6)--(16.48,7)--(23.52,7)--(24.48,6)--(38.52,6)--(39.48,7)--(42.52,7)--(43.48,6)--(43.52,6)--(44.48,5)--(45.52,5)--(46.48,6)--(47.52,6)--(48.48,7)--(49.52,7)--(50.48,8)--(54.52,8)--(55.48,7)--(68.52,7)--(69.48,8)--(69.52,8)--(70.48,9)--(70.52,9)--(71.48,10)--(75,10);
\node[left,inner sep=1.8pt,font=\scriptsize\sffamily,text=redline] at (0,11) {11};
\node[right,inner sep=1.8pt,font=\scriptsize\sffamily,text=redline] at (75,10) {11};
\draw[blueline,line width=0.55pt] (0,12)--(0.52,12)--(1.48,11)--(1.52,11)--(2.48,10)--(2.52,10)--(3.48,9)--(3.52,9)--(4.48,8)--(4.52,8)--(5.48,7)--(5.52,7)--(6.48,6)--(6.52,6)--(7.48,5)--(16.52,5)--(17.48,6)--(22.52,6)--(23.48,5)--(39.52,5)--(40.48,6)--(41.52,6)--(42.48,5)--(42.52,5)--(43.48,4)--(46.52,4)--(47.48,5)--(48.52,5)--(49.48,6)--(50.52,6)--(51.48,7)--(53.52,7)--(54.48,6)--(69.52,6)--(70.48,7)--(70.52,7)--(71.48,8)--(71.52,8)--(72.48,9)--(75,9);
\node[left,inner sep=1.8pt,font=\scriptsize\sffamily,text=blueline] at (0,12) {12};
\node[right,inner sep=1.8pt,font=\scriptsize\sffamily,text=blueline] at (75,9) {12};
\draw[blueline,line width=0.55pt] (0,13)--(7.52,13)--(8.48,12)--(8.52,12)--(9.48,11)--(9.52,11)--(10.48,10)--(10.52,10)--(11.48,9)--(11.52,9)--(12.48,8)--(12.52,8)--(13.48,7)--(14.52,7)--(15.48,8)--(24.52,8)--(25.48,7)--(37.52,7)--(38.48,8)--(40.52,8)--(41.48,9)--(44.52,9)--(45.48,10)--(47.52,10)--(48.48,9)--(48.52,9)--(49.48,8)--(49.52,8)--(50.48,7)--(50.52,7)--(51.48,6)--(52.52,6)--(53.48,5)--(70.52,5)--(71.48,6)--(71.52,6)--(72.48,7)--(72.52,7)--(73.48,8)--(75,8);
\node[left,inner sep=1.8pt,font=\scriptsize\sffamily,text=blueline] at (0,13) {13};
\node[right,inner sep=1.8pt,font=\scriptsize\sffamily,text=blueline] at (75,8) {13};
\draw[blueline,line width=0.55pt] (0,14)--(8.52,14)--(9.48,13)--(9.52,13)--(10.48,12)--(10.52,12)--(11.48,11)--(11.52,11)--(12.48,10)--(12.52,10)--(13.48,9)--(13.52,9)--(14.48,8)--(14.52,8)--(15.48,7)--(15.52,7)--(16.48,6)--(16.52,6)--(17.48,5)--(17.52,5)--(18.48,4)--(18.52,4)--(19.48,3)--(19.52,3)--(20.48,2)--(30.52,2)--(31.48,1)--(58.52,1)--(59.48,2)--(60.52,2)--(61.48,3)--(61.52,3)--(62.48,4)--(71.52,4)--(72.48,5)--(72.52,5)--(73.48,6)--(73.52,6)--(74.48,7)--(75,7);
\node[left,inner sep=1.8pt,font=\scriptsize\sffamily,text=blueline] at (0,14) {14};
\node[right,inner sep=1.8pt,font=\scriptsize\sffamily,text=blueline] at (75,7) {14};
\draw[redline,line width=0.78pt] (0,15)--(10.52,15)--(11.48,16)--(19.52,16)--(20.48,15)--(23.52,15)--(24.48,16)--(24.52,16)--(25.48,17)--(26.52,17)--(27.48,16)--(32.52,16)--(33.48,15)--(34.52,15)--(35.48,14)--(39.52,14)--(40.48,15)--(52.52,15)--(53.48,14)--(53.52,14)--(54.48,13)--(54.52,13)--(55.48,12)--(55.52,12)--(56.48,11)--(57.52,11)--(58.48,10)--(65.52,10)--(66.48,11)--(69.52,11)--(70.48,10)--(70.52,10)--(71.48,9)--(71.52,9)--(72.48,8)--(72.52,8)--(73.48,7)--(73.52,7)--(74.48,6)--(75,6);
\node[left,inner sep=1.8pt,font=\scriptsize\sffamily,text=redline] at (0,15) {15};
\node[right,inner sep=1.8pt,font=\scriptsize\sffamily,text=redline] at (75,6) {15};
\draw[blueline,line width=0.55pt] (0,16)--(10.52,16)--(11.48,15)--(15.52,15)--(16.48,14)--(17.52,14)--(18.48,13)--(20.52,13)--(21.48,12)--(28.52,12)--(29.48,11)--(33.52,11)--(34.48,12)--(36.52,12)--(37.48,13)--(40.52,13)--(41.48,14)--(51.52,14)--(52.48,13)--(52.52,13)--(53.48,12)--(53.52,12)--(54.48,11)--(54.52,11)--(55.48,10)--(56.52,10)--(57.48,9)--(66.52,9)--(67.48,10)--(68.52,10)--(69.48,9)--(69.52,9)--(70.48,8)--(70.52,8)--(71.48,7)--(71.52,7)--(72.48,6)--(72.52,6)--(73.48,5)--(75,5);
\node[left,inner sep=1.8pt,font=\scriptsize\sffamily,text=blueline] at (0,16) {16};
\node[right,inner sep=1.8pt,font=\scriptsize\sffamily,text=blueline] at (75,5) {16};
\draw[blueline,line width=0.55pt] (0,17)--(20.52,17)--(21.48,16)--(22.52,16)--(23.48,17)--(23.52,17)--(24.48,18)--(27.52,18)--(28.48,17)--(33.52,17)--(34.48,16)--(35.52,16)--(36.48,15)--(38.52,15)--(39.48,16)--(59.52,16)--(60.48,15)--(61.52,15)--(62.48,14)--(62.52,14)--(63.48,13)--(63.52,13)--(64.48,12)--(64.52,12)--(65.48,11)--(65.52,11)--(66.48,10)--(66.52,10)--(67.48,9)--(67.52,9)--(68.48,8)--(68.52,8)--(69.48,7)--(69.52,7)--(70.48,6)--(70.52,6)--(71.48,5)--(71.52,5)--(72.48,4)--(75,4);
\node[left,inner sep=1.8pt,font=\scriptsize\sffamily,text=blueline] at (0,17) {17};
\node[right,inner sep=1.8pt,font=\scriptsize\sffamily,text=blueline] at (75,4) {17};
\draw[blueline,line width=0.55pt] (0,18)--(21.52,18)--(22.48,17)--(22.52,17)--(23.48,16)--(23.52,16)--(24.48,15)--(24.52,15)--(25.48,14)--(30.52,14)--(31.48,13)--(32.52,13)--(33.48,12)--(33.52,12)--(34.48,11)--(34.52,11)--(35.48,10)--(35.52,10)--(36.48,9)--(36.52,9)--(37.48,8)--(37.52,8)--(38.48,7)--(38.52,7)--(39.48,6)--(39.52,6)--(40.48,5)--(40.52,5)--(41.48,4)--(41.52,4)--(42.48,3)--(47.52,3)--(48.48,4)--(49.52,4)--(50.48,5)--(51.52,5)--(52.48,4)--(61.52,4)--(62.48,3)--(75,3);
\node[left,inner sep=1.8pt,font=\scriptsize\sffamily,text=blueline] at (0,18) {18};
\node[right,inner sep=1.8pt,font=\scriptsize\sffamily,text=blueline] at (75,3) {18};
\draw[blueline,line width=0.55pt] (0,19)--(13.52,19)--(14.48,20)--(29.52,20)--(30.48,19)--(35.52,19)--(36.48,18)--(36.52,18)--(37.48,17)--(37.52,17)--(38.48,16)--(38.52,16)--(39.48,15)--(39.52,15)--(40.48,14)--(40.52,14)--(41.48,13)--(41.52,13)--(42.48,12)--(42.52,12)--(43.48,11)--(43.52,11)--(44.48,10)--(44.52,10)--(45.48,9)--(45.52,9)--(46.48,8)--(46.52,8)--(47.48,7)--(47.52,7)--(48.48,6)--(48.52,6)--(49.48,5)--(49.52,5)--(50.48,4)--(50.52,4)--(51.48,3)--(60.52,3)--(61.48,2)--(75,2);
\node[left,inner sep=1.8pt,font=\scriptsize\sffamily,text=blueline] at (0,19) {19};
\node[right,inner sep=1.8pt,font=\scriptsize\sffamily,text=blueline] at (75,2) {19};
\draw[redline,line width=0.78pt] (0,20)--(13.52,20)--(14.48,19)--(22.52,19)--(23.48,18)--(23.52,18)--(24.48,17)--(24.52,17)--(25.48,16)--(25.52,16)--(26.48,15)--(31.52,15)--(32.48,14)--(33.52,14)--(34.48,13)--(36.52,13)--(37.48,12)--(37.52,12)--(38.48,11)--(38.52,11)--(39.48,10)--(39.52,10)--(40.48,9)--(40.52,9)--(41.48,8)--(43.52,8)--(44.48,7)--(44.52,7)--(45.48,6)--(45.52,6)--(46.48,5)--(46.52,5)--(47.48,4)--(47.52,4)--(48.48,3)--(48.52,3)--(49.48,2)--(58.52,2)--(59.48,1)--(75,1);
\node[left,inner sep=1.8pt,font=\scriptsize\sffamily,text=redline] at (0,20) {20};
\node[right,inner sep=1.8pt,font=\scriptsize\sffamily,text=redline] at (75,1) {20};
\end{tikzpicture}%
}
\caption{The \(21\) shaded triangles are listed by their supporting wires.
Only crossings are vertices. Independent crossings may share a column.}
\label{fig:diagram}
\end{figure}
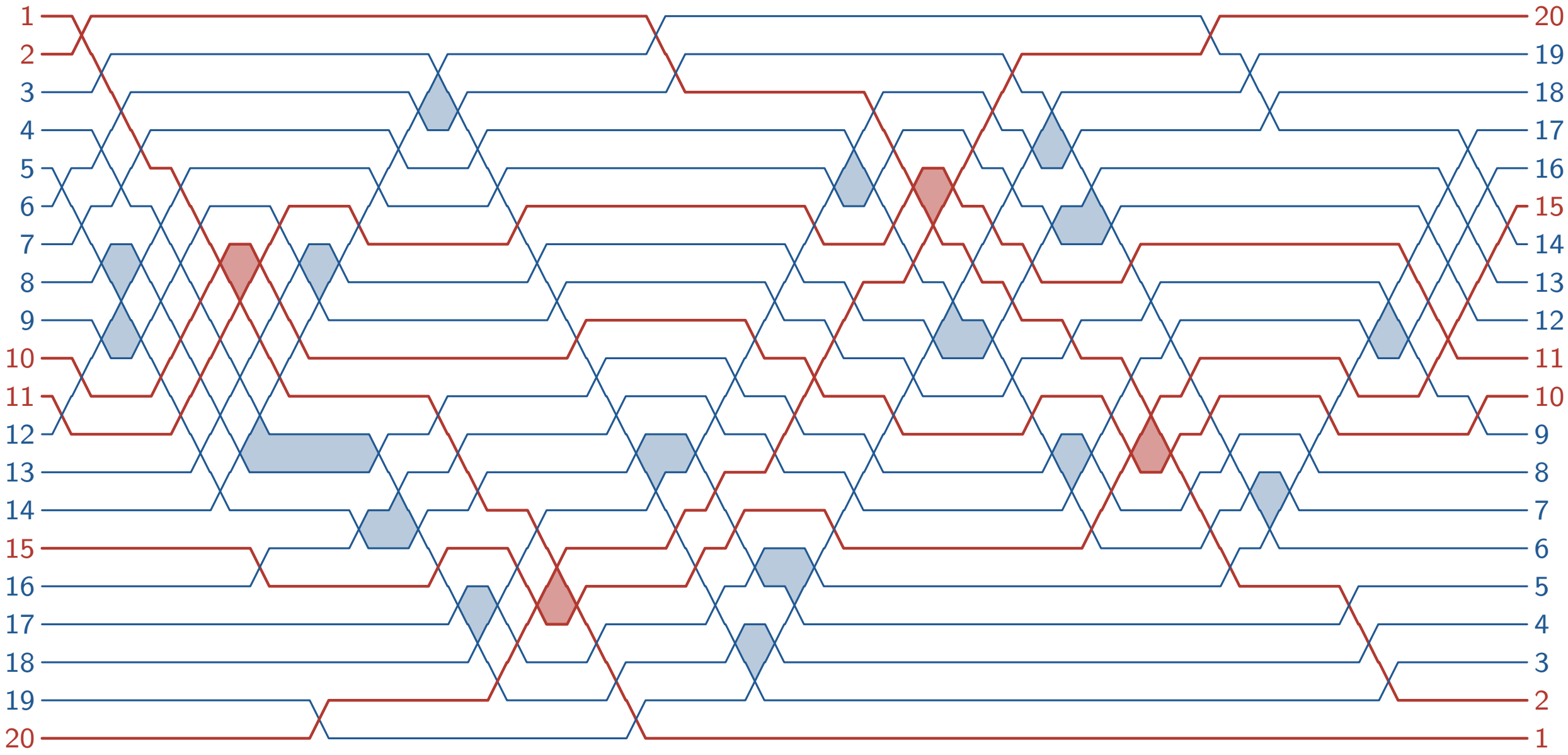

\begin{center}
\renewcommand{\arraystretch}{1.10}
\begin{tabular}{@{}l@{\quad}llllll@{}}
\toprule
\textcolor{redline}{Red (4)} & $(1,10,11)$ & $(1,15,20)$ & $(2,10,15)$ & $(2,11,20)$ & &\\
\midrule
\textcolor{blueline}{Blue (17)} & $(3,4,19)$ & $(3,5,18)$ & $(3,6,14)$ & $(4,5,16)$ & $(4,8,14)$ & $(4,17,18)$\\
 & $(5,8,12)$ & $(5,9,12)$ & $(5,17,19)$ & $(6,7,17)$ & $(6,12,13)$ & $(6,18,19)$\\
 & $(7,8,16)$ & $(7,12,18)$ & $(7,13,19)$ & $(9,13,14)$ & $(9,16,17)$ &\\
\bottomrule
\end{tabular}
\end{center}

\clearpage
\section{A counterexample in the projective plane}\label{sec:projective}

Represent the projective plane by a rectangle with antipodal boundary
points identified. The boundary represents pseudoline~\(36\). Draw
\(35\) wires with antipodal endpoints, labeled \(1,\ldots,35\) from top to bottom on
the left. Color \(5,6,11,18,19,27,28,34,36\) red and the rest blue.

For the \(595\) crossings among the wires we use the convention
of Section~\ref{sec:euclidean}. Each arrow gives a run of consecutive
positions, including both endpoints. Thus \(5\to3\) and \(6\to4\)
give the first six steps \(5,4,3,6,5,4\).

\begin{center}
\setlength{\tabcolsep}{6pt}
\small\renewcommand{\arraystretch}{1.04}
\begin{tabular}{@{}*{9}{c}@{}}
\toprule
\(5{\to}3\) & \(6{\to}4\) & \(5{\to}15\) & \(14{\to}1\) & \(16{\to}2\) & \(17{\to}13\) & \(18{\to}17\) & \(19{\to}18\) & \(20{\to}14\)\\
\(21{\to}3\) & \(10{\to}9\) & \(11{\to}10\) & \(12{\to}11\) & \(13{\to}4\) & \(14{\to}5\) & \(15{\to}6\) & \(12{\to}7\) & \(22{\to}18\)\\
\(16{\to}15\) & \(17{\to}16\) & \(13{\to}11\) & \(8{\to}10\) & \(14{\to}11\) & \(15{\to}12\) & \(18{\to}16\) & \(19{\to}17\) & \(20{\to}18\)\\
\(23{\to}2\) & \(27{\to}6\) & \(28{\to}15\) & \(11{\to}9\) & \(29{\to}26\) & \(28{\to}27\) & \(29{\to}28\) & \(30{\to}29\) & \(24{\to}22\)\\
\(18{\to}21\) & \(25{\to}22\) & \(26{\to}23\) & \(31{\to}30\) & \(12{\to}10\) & \(13{\to}7\) & \(14{\to}3\) & \(4{\to}7\) & \(27{\to}29\)\\
\(24{\to}28\) & \(32{\to}8\) & \(33{\to}21\) & \(34{\to}31\) & \(27{\to}25\) & \(28{\to}26\) & \(29{\to}22\) & \(30{\to}1\) & \(18{\to}17\)\\
\(19{\to}18\) & \(20{\to}19\) & \(21{\to}2\) & \(22{\to}11\) & \(23{\to}14\) & \(24{\to}23\) & \(25{\to}24\) & \(26{\to}25\) & \(27{\to}26\)\\
\(28{\to}27\) & \(20{\to}15\) & \(21{\to}18\) & \(29{\to}28\) & \(22{\to}19\) & \(23{\to}16\) & \(24{\to}17\) & \(30{\to}34\) & \(7{\to}6\)\\
\(8{\to}7\) & \(9{\to}3\) & \(10{\to}4\) & \(19{\to}18\) & \(25{\to}23\) & \(20{\to}19\) & \(26{\to}24\) & \(21{\to}20\) & \(22{\to}5\)\\
\(16{\to}6\) & \(17{\to}11\) & \(8{\to}7\) & \(23{\to}21\) & \(18{\to}20\) & \(19{\to}12\) & \(9{\to}8\) & \(10{\to}9\) & \(11{\to}10\)\\
\(27{\to}26\) & \(27{\to}31\) & \(30{\to}27\) & \(32{\to}33\) & \(32{\to}11\) & \(12{\to}17\) & \(16{\to}15\) & \(18{\to}16\) & \(19{\to}17\)\\
\bottomrule
\end{tabular}
\end{center}

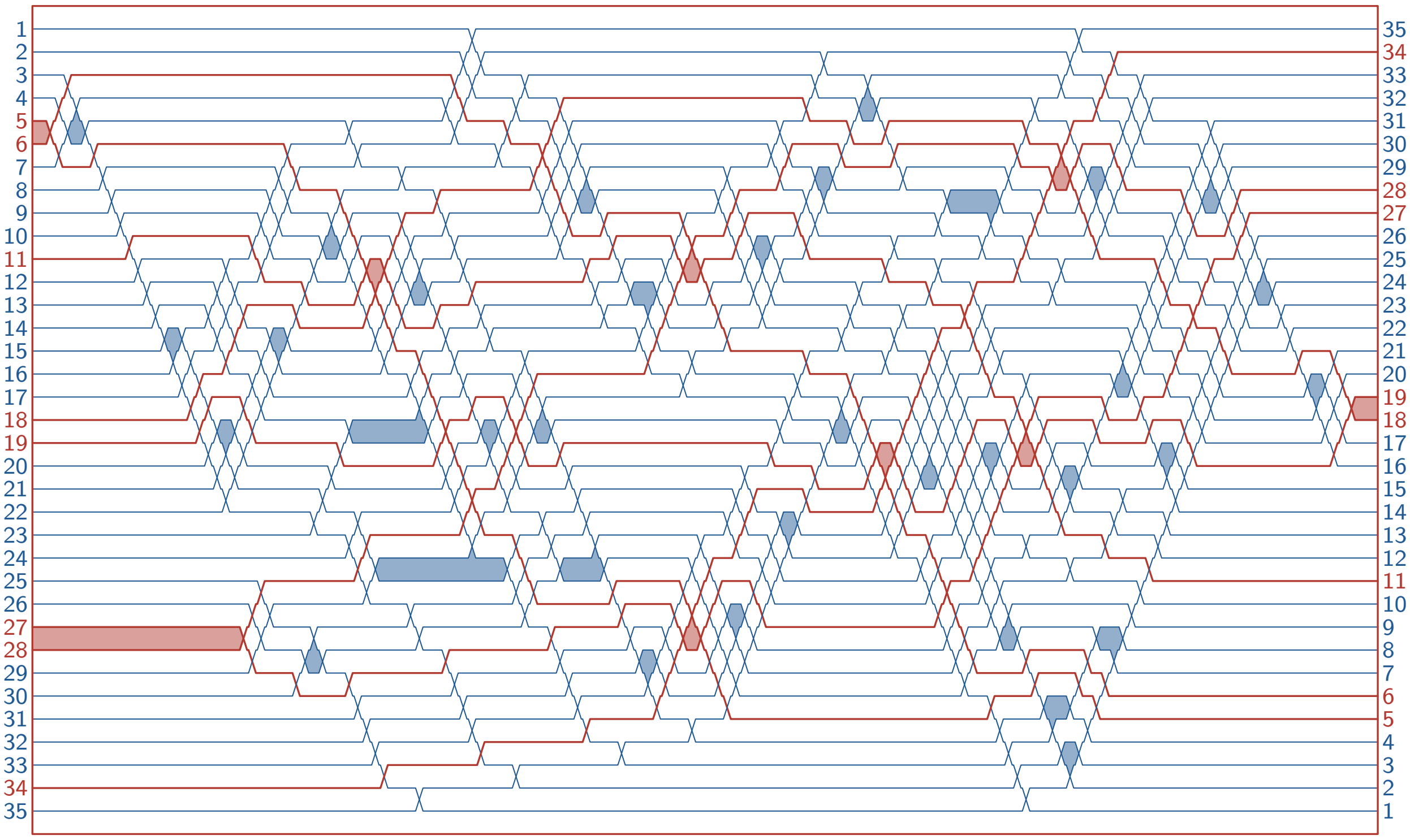
\begin{figure}[!ht]
\centering
\resizebox{\linewidth}{!}{%
\begin{tikzpicture}[x=1.07mm,y=-2.8mm,line cap=round,line join=round]
\fill[blueline!48] (63,7.5)--(63.42,8)--(63.58,8)--(64,8.5)--(63.58,9)--(62.42,9)--(62,8.5)--(62.42,8)--(62.58,8)--cycle;
\fill[blueline!48] (92,17.5)--(92.42,18)--(92.58,18)--(93,18.5)--(92.58,19)--(91.42,19)--(91,18.5)--(91.42,18)--(91.58,18)--cycle;
\fill[blueline!48] (70,13.5)--(69.58,13)--(68.42,13)--(68,12.5)--(68.42,12)--(70.58,12)--(71,12.5)--(70.58,13)--(70.42,13)--cycle;
\fill[blueline!48] (118,33.5)--(117.58,33)--(117.42,33)--(117,32.5)--(117.42,32)--(118.58,32)--(119,32.5)--(118.58,33)--(118.42,33)--cycle;
\fill[blueline!48] (116,31.5)--(115.58,31)--(115.42,31)--(115,30.5)--(115.42,30)--(117.58,30)--(118,30.5)--(117.58,31)--(116.42,31)--cycle;
\fill[blueline!48] (111,26.5)--(111.42,27)--(111.58,27)--(112,27.5)--(111.58,28)--(110.42,28)--(110,27.5)--(110.42,27)--(110.58,27)--cycle;
\fill[blueline!48] (5,4.5)--(5.42,5)--(5.58,5)--(6,5.5)--(5.58,6)--(4.42,6)--(4,5.5)--(4.42,5)--(4.58,5)--cycle;
\fill[blueline!48] (16,15.5)--(15.58,15)--(15.42,15)--(15,14.5)--(15.42,14)--(16.58,14)--(17,14.5)--(16.58,15)--(16.42,15)--cycle;
\fill[blueline!48] (64,23.5)--(64.42,24)--(64.58,24)--(65,24.5)--(64.58,25)--(60.42,25)--(60,24.5)--(60.42,24)--(63.58,24)--cycle;
\fill[blueline!48] (58,17.5)--(58.42,18)--(58.58,18)--(59,18.5)--(58.58,19)--(57.42,19)--(57,18.5)--(57.42,18)--(57.58,18)--cycle;
\fill[blueline!48] (70,29.5)--(69.58,29)--(69.42,29)--(69,28.5)--(69.42,28)--(70.58,28)--(71,28.5)--(70.58,29)--(70.42,29)--cycle;
\fill[redline!48] (0,5)--(1.58,5)--(2,5.5)--(1.58,6)--(0,6)--cycle;
\fill[redline!48] (39,12.5)--(38.58,12)--(38.42,12)--(38,11.5)--(38.42,11)--(39.58,11)--(40,11.5)--(39.58,12)--(39.42,12)--cycle;
\fill[redline!48] (75,26.5)--(75.42,27)--(75.58,27)--(76,27.5)--(75.58,28)--(74.42,28)--(74,27.5)--(74.42,27)--(74.58,27)--cycle;
\fill[redline!48] (75,10.5)--(75.42,11)--(75.58,11)--(76,11.5)--(75.58,12)--(74.42,12)--(74,11.5)--(74.42,11)--(74.58,11)--cycle;
\fill[redline!48] (97,20.5)--(96.58,20)--(96.42,20)--(96,19.5)--(96.42,19)--(97.58,19)--(98,19.5)--(97.58,20)--(97.42,20)--cycle;
\fill[blueline!48] (123,28.5)--(122.58,28)--(121.42,28)--(121,27.5)--(121.42,27)--(123.58,27)--(124,27.5)--(123.58,28)--(123.42,28)--cycle;
\fill[blueline!48] (102,19.5)--(102.42,20)--(102.58,20)--(103,20.5)--(102.58,21)--(101.42,21)--(101,20.5)--(101.42,20)--(101.58,20)--cycle;
\fill[blueline!48] (34,9.5)--(34.42,10)--(34.58,10)--(35,10.5)--(34.58,11)--(33.42,11)--(33,10.5)--(33.42,10)--(33.58,10)--cycle;
\fill[blueline!48] (44,17.5)--(44.42,18)--(44.58,18)--(45,18.5)--(44.58,19)--(36.42,19)--(36,18.5)--(36.42,18)--(43.58,18)--cycle;
\fill[blueline!48] (50,23.5)--(50.42,24)--(53.58,24)--(54,24.5)--(53.58,25)--(39.42,25)--(39,24.5)--(39.42,24)--(49.58,24)--cycle;
\fill[blueline!48] (44,11.5)--(44.42,12)--(44.58,12)--(45,12.5)--(44.58,13)--(43.42,13)--(43,12.5)--(43.42,12)--(43.58,12)--cycle;
\fill[blueline!48] (52,19.5)--(51.58,19)--(51.42,19)--(51,18.5)--(51.42,18)--(52.58,18)--(53,18.5)--(52.58,19)--(52.42,19)--cycle;
\fill[blueline!48] (83,11.5)--(82.58,11)--(82.42,11)--(82,10.5)--(82.42,10)--(83.58,10)--(84,10.5)--(83.58,11)--(83.42,11)--cycle;
\fill[redline!48] (113,18.5)--(113.42,19)--(113.58,19)--(114,19.5)--(113.58,20)--(112.42,20)--(112,19.5)--(112.42,19)--(112.58,19)--cycle;
\fill[blueline!48] (118,21.5)--(117.58,21)--(117.42,21)--(117,20.5)--(117.42,20)--(118.58,20)--(119,20.5)--(118.58,21)--(118.42,21)--cycle;
\fill[blueline!48] (28,15.5)--(27.58,15)--(27.42,15)--(27,14.5)--(27.42,14)--(28.58,14)--(29,14.5)--(28.58,15)--(28.42,15)--cycle;
\fill[blueline!48] (109,20.5)--(108.58,20)--(108.42,20)--(108,19.5)--(108.42,19)--(109.58,19)--(110,19.5)--(109.58,20)--(109.42,20)--cycle;
\fill[blueline!48] (129,20.5)--(128.58,20)--(128.42,20)--(128,19.5)--(128.42,19)--(129.58,19)--(130,19.5)--(129.58,20)--(129.42,20)--cycle;
\fill[blueline!48] (124,15.5)--(124.42,16)--(124.58,16)--(125,16.5)--(124.58,17)--(123.42,17)--(123,16.5)--(123.42,16)--(123.58,16)--cycle;
\fill[blueline!48] (22,19.5)--(21.58,19)--(21.42,19)--(21,18.5)--(21.42,18)--(22.58,18)--(23,18.5)--(22.58,19)--(22.42,19)--cycle;
\fill[blueline!48] (146,17.5)--(145.58,17)--(145.42,17)--(145,16.5)--(145.42,16)--(146.58,16)--(147,16.5)--(146.58,17)--(146.42,17)--cycle;
\fill[blueline!48] (140,11.5)--(140.42,12)--(140.58,12)--(141,12.5)--(140.58,13)--(139.42,13)--(139,12.5)--(139.42,12)--(139.58,12)--cycle;
\fill[blueline!48] (95,3.5)--(95.42,4)--(95.58,4)--(96,4.5)--(95.58,5)--(94.42,5)--(94,4.5)--(94.42,4)--(94.58,4)--cycle;
\fill[blueline!48] (109,9.5)--(108.58,9)--(104.42,9)--(104,8.5)--(104.42,8)--(109.58,8)--(110,8.5)--(109.58,9)--(109.42,9)--cycle;
\fill[redline!48] (153,18)--(150.42,18)--(150,17.5)--(150.42,17)--(153,17)--cycle;
\fill[redline!48] (117,6.5)--(117.42,7)--(117.58,7)--(118,7.5)--(117.58,8)--(116.42,8)--(116,7.5)--(116.42,7)--(116.58,7)--cycle;
\fill[blueline!48] (86,23.5)--(85.58,23)--(85.42,23)--(85,22.5)--(85.42,22)--(86.58,22)--(87,22.5)--(86.58,23)--(86.42,23)--cycle;
\fill[blueline!48] (90,8.5)--(89.58,8)--(89.42,8)--(89,7.5)--(89.42,7)--(90.58,7)--(91,7.5)--(90.58,8)--(90.42,8)--cycle;
\fill[blueline!48] (121,8.5)--(120.58,8)--(120.42,8)--(120,7.5)--(120.42,7)--(121.58,7)--(122,7.5)--(121.58,8)--(121.42,8)--cycle;
\fill[blueline!48] (134,7.5)--(134.42,8)--(134.58,8)--(135,8.5)--(134.58,9)--(133.42,9)--(133,8.5)--(133.42,8)--(133.58,8)--cycle;
\fill[blueline!48] (32,27.5)--(32.42,28)--(32.58,28)--(33,28.5)--(32.58,29)--(31.42,29)--(31,28.5)--(31.42,28)--(31.58,28)--cycle;
\fill[blueline!48] (80,27.5)--(79.58,27)--(79.42,27)--(79,26.5)--(79.42,26)--(80.58,26)--(81,26.5)--(80.58,27)--(80.42,27)--cycle;
\fill[redline!48] (0,27)--(23.58,27)--(24,27.5)--(23.58,28)--(0,28)--cycle;
\draw[blueline,line width=.40pt] (0,1)--(49.58,1)--(50.42,2)--(50.58,2)--(51.42,3)--(55.58,3)--(56.42,4)--(59.58,4)--(60.42,5)--(60.58,5)--(61.42,6)--(61.58,6)--(62.42,7)--(62.58,7)--(63.42,8)--(63.58,8)--(64.42,9)--(64.58,9)--(65.42,10)--(65.58,10)--(66.42,11)--(66.58,11)--(67.42,12)--(67.58,12)--(68.42,13)--(69.58,13)--(70.42,14)--(70.58,14)--(71.42,15)--(74.58,15)--(75.42,16)--(86.58,16)--(87.42,17)--(91.58,17)--(92.42,18)--(92.58,18)--(93.42,19)--(93.58,19)--(94.42,20)--(94.58,20)--(95.42,21)--(95.58,21)--(96.42,22)--(96.58,22)--(97.42,23)--(97.58,23)--(98.42,24)--(100.58,24)--(101.42,25)--(101.58,25)--(102.42,26)--(102.58,26)--(103.42,27)--(103.58,27)--(104.42,28)--(104.58,28)--(105.42,29)--(105.58,29)--(106.42,30)--(108.58,30)--(109.42,31)--(109.58,31)--(110.42,32)--(110.58,32)--(111.42,33)--(111.58,33)--(112.42,34)--(112.58,34)--(113.42,35)--(153,35);
\node[left,text=blueline,inner sep=1.4pt,font=\sffamily\scriptsize] at (0,1) {1};
\node[right,text=blueline,inner sep=1.4pt,font=\sffamily\scriptsize] at (153,35) {1};
\draw[blueline,line width=.40pt] (0,2)--(48.58,2)--(49.42,3)--(49.58,3)--(50.42,4)--(54.58,4)--(55.42,5)--(58.58,5)--(59.42,6)--(59.58,6)--(60.42,7)--(60.58,7)--(61.42,8)--(61.58,8)--(62.42,9)--(63.58,9)--(64.42,8)--(77.58,8)--(78.42,9)--(78.58,9)--(79.42,10)--(79.58,10)--(80.42,11)--(80.58,11)--(81.42,12)--(81.58,12)--(82.42,13)--(82.58,13)--(83.42,14)--(91.58,14)--(92.42,15)--(96.58,15)--(97.42,16)--(100.58,16)--(101.42,17)--(101.58,17)--(102.42,18)--(102.58,18)--(103.42,19)--(103.58,19)--(104.42,20)--(104.58,20)--(105.42,21)--(105.58,21)--(106.42,22)--(106.58,22)--(107.42,23)--(107.58,23)--(108.42,24)--(108.58,24)--(109.42,25)--(109.58,25)--(110.42,26)--(110.58,26)--(111.42,27)--(111.58,27)--(112.42,28)--(112.58,28)--(113.42,29)--(113.58,29)--(114.42,30)--(114.58,30)--(115.42,31)--(115.58,31)--(116.42,32)--(116.58,32)--(117.42,33)--(117.58,33)--(118.42,34)--(153,34);
\node[left,text=blueline,inner sep=1.4pt,font=\sffamily\scriptsize] at (0,2) {2};
\node[right,text=blueline,inner sep=1.4pt,font=\sffamily\scriptsize] at (153,34) {2};
\draw[blueline,line width=.40pt] (0,3)--(3.58,3)--(4.42,4)--(4.58,4)--(5.42,5)--(5.58,5)--(6.42,6)--(6.58,6)--(7.42,7)--(7.58,7)--(8.42,8)--(8.58,8)--(9.42,9)--(9.58,9)--(10.42,10)--(10.58,10)--(11.42,11)--(11.58,11)--(12.42,12)--(12.58,12)--(13.42,13)--(13.58,13)--(14.42,14)--(14.58,14)--(15.42,15)--(15.58,15)--(16.42,16)--(16.58,16)--(17.42,17)--(17.58,17)--(18.42,18)--(18.58,18)--(19.42,19)--(19.58,19)--(20.42,20)--(20.58,20)--(21.42,21)--(21.58,21)--(22.42,22)--(31.58,22)--(32.42,23)--(35.58,23)--(36.42,24)--(36.58,24)--(37.42,25)--(37.58,25)--(38.42,26)--(42.58,26)--(43.42,27)--(43.58,27)--(44.42,28)--(46.58,28)--(47.42,29)--(47.58,29)--(48.42,30)--(48.58,30)--(49.42,31)--(49.58,31)--(50.42,32)--(50.58,32)--(51.42,33)--(54.58,33)--(55.42,34)--(111.58,34)--(112.42,33)--(116.58,33)--(117.42,32)--(118.58,32)--(119.42,33)--(153,33);
\node[left,text=blueline,inner sep=1.4pt,font=\sffamily\scriptsize] at (0,3) {3};
\node[right,text=blueline,inner sep=1.4pt,font=\sffamily\scriptsize] at (153,33) {3};
\draw[blueline,line width=.40pt] (0,4)--(2.58,4)--(3.42,5)--(3.58,5)--(4.42,6)--(5.58,6)--(6.42,5)--(35.58,5)--(36.42,6)--(36.58,6)--(37.42,7)--(41.58,7)--(42.42,8)--(45.58,8)--(46.42,9)--(46.58,9)--(47.42,10)--(47.58,10)--(48.42,11)--(48.58,11)--(49.42,12)--(49.58,12)--(50.42,13)--(50.58,13)--(51.42,14)--(51.58,14)--(52.42,15)--(55.58,15)--(56.42,16)--(56.58,16)--(57.42,17)--(57.58,17)--(58.42,18)--(58.58,18)--(59.42,19)--(59.58,19)--(60.42,20)--(60.58,20)--(61.42,21)--(61.58,21)--(62.42,22)--(62.58,22)--(63.42,23)--(63.58,23)--(64.42,24)--(64.58,24)--(65.42,25)--(65.58,25)--(66.42,26)--(66.58,26)--(67.42,27)--(67.58,27)--(68.42,28)--(68.58,28)--(69.42,29)--(69.58,29)--(70.42,30)--(70.58,30)--(71.42,31)--(74.58,31)--(75.42,32)--(109.58,32)--(110.42,31)--(114.58,31)--(115.42,30)--(117.58,30)--(118.42,31)--(119.58,31)--(120.42,32)--(153,32);
\node[left,text=blueline,inner sep=1.4pt,font=\sffamily\scriptsize] at (0,4) {4};
\node[right,text=blueline,inner sep=1.4pt,font=\sffamily\scriptsize] at (153,32) {4};
\draw[redline,line width=.65pt] (0,5)--(1.58,5)--(2.42,6)--(2.58,6)--(3.42,7)--(6.58,7)--(7.42,6)--(28.58,6)--(29.42,7)--(29.58,7)--(30.42,8)--(34.58,8)--(35.42,9)--(35.58,9)--(36.42,10)--(36.58,10)--(37.42,11)--(37.58,11)--(38.42,12)--(38.58,12)--(39.42,13)--(39.58,13)--(40.42,14)--(40.58,14)--(41.42,15)--(43.58,15)--(44.42,16)--(44.58,16)--(45.42,17)--(45.58,17)--(46.42,18)--(46.58,18)--(47.42,19)--(47.58,19)--(48.42,20)--(48.58,20)--(49.42,21)--(49.58,21)--(50.42,22)--(50.58,22)--(51.42,23)--(54.58,23)--(55.42,24)--(55.58,24)--(56.42,25)--(56.58,25)--(57.42,26)--(65.58,26)--(66.42,25)--(73.58,25)--(74.42,26)--(74.58,26)--(75.42,27)--(75.58,27)--(76.42,28)--(76.58,28)--(77.42,29)--(77.58,29)--(78.42,30)--(78.58,30)--(79.42,31)--(108.58,31)--(109.42,30)--(113.58,30)--(114.42,29)--(118.58,29)--(119.42,30)--(120.58,30)--(121.42,31)--(153,31);
\node[left,text=redline,inner sep=1.4pt,font=\sffamily\scriptsize] at (0,5) {5};
\node[right,text=redline,inner sep=1.4pt,font=\sffamily\scriptsize] at (153,31) {5};
\draw[redline,line width=.65pt] (0,6)--(1.58,6)--(2.42,5)--(2.58,5)--(3.42,4)--(3.58,4)--(4.42,3)--(47.58,3)--(48.42,4)--(48.58,4)--(49.42,5)--(53.58,5)--(54.42,6)--(57.58,6)--(58.42,7)--(58.58,7)--(59.42,8)--(59.58,8)--(60.42,9)--(60.58,9)--(61.42,10)--(64.58,10)--(65.42,9)--(73.58,9)--(74.42,10)--(74.58,10)--(75.42,11)--(75.58,11)--(76.42,12)--(76.58,12)--(77.42,13)--(77.58,13)--(78.42,14)--(78.58,14)--(79.42,15)--(87.58,15)--(88.42,16)--(92.58,16)--(93.42,17)--(93.58,17)--(94.42,18)--(94.58,18)--(95.42,19)--(95.58,19)--(96.42,20)--(96.58,20)--(97.42,21)--(97.58,21)--(98.42,22)--(98.58,22)--(99.42,23)--(101.58,23)--(102.42,24)--(102.58,24)--(103.42,25)--(103.58,25)--(104.42,26)--(104.58,26)--(105.42,27)--(105.58,27)--(106.42,28)--(106.58,28)--(107.42,29)--(112.58,29)--(113.42,28)--(119.58,28)--(120.42,29)--(121.58,29)--(122.42,30)--(153,30);
\node[left,text=redline,inner sep=1.4pt,font=\sffamily\scriptsize] at (0,6) {6};
\node[right,text=redline,inner sep=1.4pt,font=\sffamily\scriptsize] at (153,30) {6};
\draw[blueline,line width=.40pt] (0,7)--(2.58,7)--(3.42,6)--(3.58,6)--(4.42,5)--(4.58,5)--(5.42,4)--(46.58,4)--(47.42,5)--(47.58,5)--(48.42,6)--(52.58,6)--(53.42,7)--(56.58,7)--(57.42,8)--(57.58,8)--(58.42,9)--(58.58,9)--(59.42,10)--(59.58,10)--(60.42,11)--(62.58,11)--(63.42,12)--(63.58,12)--(64.42,13)--(64.58,13)--(65.42,14)--(68.58,14)--(69.42,15)--(69.58,15)--(70.42,16)--(73.58,16)--(74.42,17)--(85.58,17)--(86.42,18)--(90.58,18)--(91.42,19)--(92.58,19)--(93.42,18)--(93.58,18)--(94.42,17)--(99.58,17)--(100.42,18)--(100.58,18)--(101.42,19)--(101.58,19)--(102.42,20)--(102.58,20)--(103.42,21)--(103.58,21)--(104.42,22)--(104.58,22)--(105.42,23)--(105.58,23)--(106.42,24)--(106.58,24)--(107.42,25)--(107.58,25)--(108.42,26)--(108.58,26)--(109.42,27)--(109.58,27)--(110.42,28)--(111.58,28)--(112.42,27)--(120.58,27)--(121.42,28)--(122.58,28)--(123.42,29)--(153,29);
\node[left,text=blueline,inner sep=1.4pt,font=\sffamily\scriptsize] at (0,7) {7};
\node[right,text=blueline,inner sep=1.4pt,font=\sffamily\scriptsize] at (153,29) {7};
\draw[blueline,line width=.40pt] (0,8)--(7.58,8)--(8.42,7)--(27.58,7)--(28.42,8)--(28.58,8)--(29.42,9)--(33.58,9)--(34.42,10)--(34.58,10)--(35.42,11)--(35.58,11)--(36.42,12)--(36.58,12)--(37.42,13)--(37.58,13)--(38.42,14)--(38.58,14)--(39.42,15)--(39.58,15)--(40.42,16)--(42.58,16)--(43.42,17)--(43.58,17)--(44.42,18)--(44.58,18)--(45.42,19)--(45.58,19)--(46.42,20)--(46.58,20)--(47.42,21)--(47.58,21)--(48.42,22)--(48.58,22)--(49.42,23)--(49.58,23)--(50.42,24)--(53.58,24)--(54.42,25)--(54.58,25)--(55.42,26)--(55.58,26)--(56.42,27)--(58.58,27)--(59.42,28)--(59.58,28)--(60.42,29)--(60.58,29)--(61.42,30)--(61.58,30)--(62.42,31)--(62.58,31)--(63.42,32)--(66.58,32)--(67.42,33)--(110.58,33)--(111.42,32)--(115.58,32)--(116.42,31)--(117.58,31)--(118.42,30)--(118.58,30)--(119.42,29)--(119.58,29)--(120.42,28)--(120.58,28)--(121.42,27)--(123.58,27)--(124.42,28)--(153,28);
\node[left,text=blueline,inner sep=1.4pt,font=\sffamily\scriptsize] at (0,8) {8};
\node[right,text=blueline,inner sep=1.4pt,font=\sffamily\scriptsize] at (153,28) {8};
\draw[blueline,line width=.40pt] (0,9)--(8.58,9)--(9.42,8)--(26.58,8)--(27.42,9)--(27.58,9)--(28.42,10)--(32.58,10)--(33.42,11)--(34.58,11)--(35.42,10)--(35.58,10)--(36.42,9)--(41.58,9)--(42.42,10)--(42.58,10)--(43.42,11)--(43.58,11)--(44.42,12)--(44.58,12)--(45.42,13)--(45.58,13)--(46.42,14)--(46.58,14)--(47.42,15)--(47.58,15)--(48.42,16)--(48.58,16)--(49.42,17)--(49.58,17)--(50.42,18)--(50.58,18)--(51.42,19)--(51.58,19)--(52.42,20)--(52.58,20)--(53.42,21)--(53.58,21)--(54.42,22)--(57.58,22)--(58.42,23)--(58.58,23)--(59.42,24)--(59.58,24)--(60.42,25)--(64.58,25)--(65.42,24)--(74.58,24)--(75.42,25)--(75.58,25)--(76.42,26)--(76.58,26)--(77.42,27)--(77.58,27)--(78.42,28)--(78.58,28)--(79.42,29)--(79.58,29)--(80.42,30)--(105.58,30)--(106.42,29)--(106.58,29)--(107.42,28)--(109.58,28)--(110.42,27)--(110.58,27)--(111.42,26)--(124.58,26)--(125.42,27)--(153,27);
\node[left,text=blueline,inner sep=1.4pt,font=\sffamily\scriptsize] at (0,9) {9};
\node[right,text=blueline,inner sep=1.4pt,font=\sffamily\scriptsize] at (153,27) {9};
\draw[blueline,line width=.40pt] (0,10)--(9.58,10)--(10.42,9)--(25.58,9)--(26.42,10)--(26.58,10)--(27.42,11)--(31.58,11)--(32.42,12)--(35.58,12)--(36.42,11)--(36.58,11)--(37.42,10)--(40.58,10)--(41.42,11)--(41.58,11)--(42.42,12)--(42.58,12)--(43.42,13)--(44.58,13)--(45.42,12)--(48.58,12)--(49.42,11)--(59.58,11)--(60.42,10)--(60.58,10)--(61.42,9)--(61.58,9)--(62.42,8)--(62.58,8)--(63.42,7)--(78.58,7)--(79.42,8)--(79.58,8)--(80.42,9)--(80.58,9)--(81.42,10)--(81.58,10)--(82.42,11)--(82.58,11)--(83.42,12)--(83.58,12)--(84.42,13)--(92.58,13)--(93.42,14)--(97.58,14)--(98.42,15)--(101.58,15)--(102.42,16)--(102.58,16)--(103.42,17)--(103.58,17)--(104.42,18)--(104.58,18)--(105.42,19)--(105.58,19)--(106.42,20)--(106.58,20)--(107.42,21)--(107.58,21)--(108.42,22)--(108.58,22)--(109.42,23)--(112.58,23)--(113.42,24)--(117.58,24)--(118.42,25)--(125.58,25)--(126.42,26)--(153,26);
\node[left,text=blueline,inner sep=1.4pt,font=\sffamily\scriptsize] at (0,10) {10};
\node[right,text=blueline,inner sep=1.4pt,font=\sffamily\scriptsize] at (153,26) {10};
\draw[redline,line width=.65pt] (0,11)--(10.58,11)--(11.42,10)--(24.58,10)--(25.42,11)--(25.58,11)--(26.42,12)--(30.58,12)--(31.42,13)--(36.58,13)--(37.42,12)--(37.58,12)--(38.42,11)--(39.58,11)--(40.42,12)--(40.58,12)--(41.42,13)--(41.58,13)--(42.42,14)--(45.58,14)--(46.42,13)--(49.58,13)--(50.42,12)--(62.58,12)--(63.42,11)--(65.58,11)--(66.42,10)--(72.58,10)--(73.42,11)--(73.58,11)--(74.42,12)--(75.58,12)--(76.42,11)--(79.58,11)--(80.42,10)--(80.58,10)--(81.42,9)--(86.58,9)--(87.42,10)--(87.58,10)--(88.42,11)--(96.58,11)--(97.42,12)--(101.58,12)--(102.42,13)--(105.58,13)--(106.42,14)--(106.58,14)--(107.42,15)--(107.58,15)--(108.42,16)--(108.58,16)--(109.42,17)--(111.58,17)--(112.42,18)--(112.58,18)--(113.42,19)--(113.58,19)--(114.42,20)--(114.58,20)--(115.42,21)--(115.58,21)--(116.42,22)--(116.58,22)--(117.42,23)--(121.58,23)--(122.42,24)--(126.58,24)--(127.42,25)--(153,25);
\node[left,text=redline,inner sep=1.4pt,font=\sffamily\scriptsize] at (0,11) {11};
\node[right,text=redline,inner sep=1.4pt,font=\sffamily\scriptsize] at (153,25) {11};
\draw[blueline,line width=.40pt] (0,12)--(11.58,12)--(12.42,11)--(21.58,11)--(22.42,12)--(22.58,12)--(23.42,13)--(23.58,13)--(24.42,14)--(26.58,14)--(27.42,15)--(27.58,15)--(28.42,16)--(39.58,16)--(40.42,15)--(40.58,15)--(41.42,14)--(41.58,14)--(42.42,13)--(42.58,13)--(43.42,12)--(43.58,12)--(44.42,11)--(47.58,11)--(48.42,10)--(58.58,10)--(59.42,9)--(59.58,9)--(60.42,8)--(60.58,8)--(61.42,7)--(61.58,7)--(62.42,6)--(83.58,6)--(84.42,7)--(84.58,7)--(85.42,8)--(87.58,8)--(88.42,9)--(88.58,9)--(89.42,10)--(97.58,10)--(98.42,11)--(102.58,11)--(103.42,12)--(106.58,12)--(107.42,13)--(107.58,13)--(108.42,14)--(108.58,14)--(109.42,15)--(109.58,15)--(110.42,16)--(112.58,16)--(113.42,17)--(113.58,17)--(114.42,18)--(114.58,18)--(115.42,19)--(115.58,19)--(116.42,20)--(116.58,20)--(117.42,21)--(117.58,21)--(118.42,22)--(122.58,22)--(123.42,23)--(127.58,23)--(128.42,24)--(153,24);
\node[left,text=blueline,inner sep=1.4pt,font=\sffamily\scriptsize] at (0,12) {12};
\node[right,text=blueline,inner sep=1.4pt,font=\sffamily\scriptsize] at (153,24) {12};
\draw[blueline,line width=.40pt] (0,13)--(12.58,13)--(13.42,12)--(20.58,12)--(21.42,13)--(21.58,13)--(22.42,14)--(22.58,14)--(23.42,15)--(25.58,15)--(26.42,16)--(26.58,16)--(27.42,17)--(42.58,17)--(43.42,16)--(43.58,16)--(44.42,15)--(46.58,15)--(47.42,14)--(50.58,14)--(51.42,13)--(63.58,13)--(64.42,12)--(66.58,12)--(67.42,11)--(71.58,11)--(72.42,12)--(72.58,12)--(73.42,13)--(76.58,13)--(77.42,12)--(80.58,12)--(81.42,11)--(81.58,11)--(82.42,10)--(83.58,10)--(84.42,11)--(84.58,11)--(85.42,12)--(93.58,12)--(94.42,13)--(98.58,13)--(99.42,14)--(102.58,14)--(103.42,15)--(103.58,15)--(104.42,16)--(104.58,16)--(105.42,17)--(105.58,17)--(106.42,18)--(106.58,18)--(107.42,19)--(107.58,19)--(108.42,20)--(108.58,20)--(109.42,21)--(109.58,21)--(110.42,22)--(115.58,22)--(116.42,21)--(116.58,21)--(117.42,20)--(118.58,20)--(119.42,21)--(123.58,21)--(124.42,22)--(128.58,22)--(129.42,23)--(153,23);
\node[left,text=blueline,inner sep=1.4pt,font=\sffamily\scriptsize] at (0,13) {13};
\node[right,text=blueline,inner sep=1.4pt,font=\sffamily\scriptsize] at (153,23) {13};
\draw[blueline,line width=.40pt] (0,14)--(13.58,14)--(14.42,13)--(19.58,13)--(20.42,14)--(20.58,14)--(21.42,15)--(21.58,15)--(22.42,16)--(24.58,16)--(25.42,17)--(25.58,17)--(26.42,18)--(35.58,18)--(36.42,19)--(44.58,19)--(45.42,18)--(45.58,18)--(46.42,17)--(48.58,17)--(49.42,16)--(54.58,16)--(55.42,17)--(55.58,17)--(56.42,18)--(56.58,18)--(57.42,19)--(58.58,19)--(59.42,18)--(84.58,18)--(85.42,19)--(89.58,19)--(90.42,20)--(93.58,20)--(94.42,19)--(94.58,19)--(95.42,18)--(98.58,18)--(99.42,19)--(99.58,19)--(100.42,20)--(100.58,20)--(101.42,21)--(102.58,21)--(103.42,20)--(103.58,20)--(104.42,19)--(104.58,19)--(105.42,18)--(105.58,18)--(106.42,17)--(108.58,17)--(109.42,16)--(109.58,16)--(110.42,15)--(123.58,15)--(124.42,16)--(124.58,16)--(125.42,17)--(125.58,17)--(126.42,18)--(126.58,18)--(127.42,19)--(127.58,19)--(128.42,20)--(128.58,20)--(129.42,21)--(129.58,21)--(130.42,22)--(153,22);
\node[left,text=blueline,inner sep=1.4pt,font=\sffamily\scriptsize] at (0,14) {14};
\node[right,text=blueline,inner sep=1.4pt,font=\sffamily\scriptsize] at (153,22) {14};
\draw[blueline,line width=.40pt] (0,15)--(14.58,15)--(15.42,14)--(16.58,14)--(17.42,15)--(17.58,15)--(18.42,16)--(18.58,16)--(19.42,17)--(19.58,17)--(20.42,18)--(20.58,18)--(21.42,19)--(21.58,19)--(22.42,20)--(22.58,20)--(23.42,21)--(32.58,21)--(33.42,22)--(36.58,22)--(37.42,23)--(37.58,23)--(38.42,24)--(38.58,24)--(39.42,25)--(53.58,25)--(54.42,24)--(54.58,24)--(55.42,23)--(57.58,23)--(58.42,22)--(61.58,22)--(62.42,21)--(79.58,21)--(80.42,22)--(80.58,22)--(81.42,23)--(83.58,23)--(84.42,24)--(84.58,24)--(85.42,25)--(100.58,25)--(101.42,24)--(101.58,24)--(102.42,23)--(104.58,23)--(105.42,22)--(105.58,22)--(106.42,21)--(106.58,21)--(107.42,20)--(107.58,20)--(108.42,19)--(109.58,19)--(110.42,20)--(110.58,20)--(111.42,21)--(114.58,21)--(115.42,20)--(115.58,20)--(116.42,19)--(119.58,19)--(120.42,20)--(127.58,20)--(128.42,19)--(129.58,19)--(130.42,20)--(130.58,20)--(131.42,21)--(153,21);
\node[left,text=blueline,inner sep=1.4pt,font=\sffamily\scriptsize] at (0,15) {15};
\node[right,text=blueline,inner sep=1.4pt,font=\sffamily\scriptsize] at (153,21) {15};
\draw[blueline,line width=.40pt] (0,16)--(15.58,16)--(16.42,15)--(16.58,15)--(17.42,14)--(19.58,14)--(20.42,13)--(20.58,13)--(21.42,12)--(21.58,12)--(22.42,11)--(24.58,11)--(25.42,10)--(25.58,10)--(26.42,9)--(26.58,9)--(27.42,8)--(27.58,8)--(28.42,7)--(28.58,7)--(29.42,6)--(35.58,6)--(36.42,5)--(46.58,5)--(47.42,4)--(47.58,4)--(48.42,3)--(48.58,3)--(49.42,2)--(49.58,2)--(50.42,1)--(118.58,1)--(119.42,2)--(122.58,2)--(123.42,3)--(125.58,3)--(126.42,4)--(126.58,4)--(127.42,5)--(133.58,5)--(134.42,6)--(134.58,6)--(135.42,7)--(135.58,7)--(136.42,8)--(136.58,8)--(137.42,9)--(137.58,9)--(138.42,10)--(138.58,10)--(139.42,11)--(139.58,11)--(140.42,12)--(140.58,12)--(141.42,13)--(141.58,13)--(142.42,14)--(142.58,14)--(143.42,15)--(143.58,15)--(144.42,16)--(144.58,16)--(145.42,17)--(145.58,17)--(146.42,18)--(146.58,18)--(147.42,19)--(147.58,19)--(148.42,20)--(153,20);
\node[left,text=blueline,inner sep=1.4pt,font=\sffamily\scriptsize] at (0,16) {16};
\node[right,text=blueline,inner sep=1.4pt,font=\sffamily\scriptsize] at (153,20) {16};
\draw[blueline,line width=.40pt] (0,17)--(16.58,17)--(17.42,16)--(17.58,16)--(18.42,15)--(20.58,15)--(21.42,14)--(21.58,14)--(22.42,13)--(22.58,13)--(23.42,12)--(25.58,12)--(26.42,11)--(26.58,11)--(27.42,10)--(27.58,10)--(28.42,9)--(28.58,9)--(29.42,8)--(29.58,8)--(30.42,7)--(36.58,7)--(37.42,6)--(47.58,6)--(48.42,5)--(48.58,5)--(49.42,4)--(49.58,4)--(50.42,3)--(50.58,3)--(51.42,2)--(89.58,2)--(90.42,3)--(94.58,3)--(95.42,4)--(95.58,4)--(96.42,5)--(96.58,5)--(97.42,6)--(97.58,6)--(98.42,7)--(98.58,7)--(99.42,8)--(103.58,8)--(104.42,9)--(108.58,9)--(109.42,10)--(112.58,10)--(113.42,11)--(116.58,11)--(117.42,12)--(126.58,12)--(127.42,13)--(127.58,13)--(128.42,14)--(130.58,14)--(131.42,15)--(133.58,15)--(134.42,16)--(134.58,16)--(135.42,17)--(144.58,17)--(145.42,16)--(146.58,16)--(147.42,17)--(147.58,17)--(148.42,18)--(148.58,18)--(149.42,19)--(153,19);
\node[left,text=blueline,inner sep=1.4pt,font=\sffamily\scriptsize] at (0,17) {17};
\node[right,text=blueline,inner sep=1.4pt,font=\sffamily\scriptsize] at (153,19) {17};
\draw[redline,line width=.65pt] (0,18)--(17.58,18)--(18.42,17)--(18.58,17)--(19.42,16)--(21.58,16)--(22.42,15)--(22.58,15)--(23.42,14)--(23.58,14)--(24.42,13)--(29.58,13)--(30.42,14)--(37.58,14)--(38.42,13)--(38.58,13)--(39.42,12)--(39.58,12)--(40.42,11)--(40.58,11)--(41.42,10)--(41.58,10)--(42.42,9)--(45.58,9)--(46.42,8)--(56.58,8)--(57.42,7)--(57.58,7)--(58.42,6)--(58.58,6)--(59.42,5)--(59.58,5)--(60.42,4)--(87.58,4)--(88.42,5)--(92.58,5)--(93.42,6)--(96.58,6)--(97.42,5)--(112.58,5)--(113.42,6)--(116.58,6)--(117.42,7)--(117.58,7)--(118.42,8)--(118.58,8)--(119.42,9)--(119.58,9)--(120.42,10)--(120.58,10)--(121.42,11)--(127.58,11)--(128.42,12)--(128.58,12)--(129.42,13)--(131.58,13)--(132.42,14)--(134.58,14)--(135.42,15)--(135.58,15)--(136.42,16)--(143.58,16)--(144.42,15)--(147.58,15)--(148.42,16)--(148.58,16)--(149.42,17)--(149.58,17)--(150.42,18)--(153,18);
\node[left,text=redline,inner sep=1.4pt,font=\sffamily\scriptsize] at (0,18) {18};
\node[right,text=redline,inner sep=1.4pt,font=\sffamily\scriptsize] at (153,18) {18};
\draw[redline,line width=.65pt] (0,19)--(18.58,19)--(19.42,18)--(19.58,18)--(20.42,17)--(23.58,17)--(24.42,18)--(24.58,18)--(25.42,19)--(34.58,19)--(35.42,20)--(45.58,20)--(46.42,19)--(46.58,19)--(47.42,18)--(49.58,18)--(50.42,17)--(53.58,17)--(54.42,18)--(54.58,18)--(55.42,19)--(55.58,19)--(56.42,20)--(59.58,20)--(60.42,19)--(83.58,19)--(84.42,20)--(88.58,20)--(89.42,21)--(94.58,21)--(95.42,20)--(95.58,20)--(96.42,19)--(97.58,19)--(98.42,20)--(98.58,20)--(99.42,21)--(99.58,21)--(100.42,22)--(103.58,22)--(104.42,21)--(104.58,21)--(105.42,20)--(105.58,20)--(106.42,19)--(106.58,19)--(107.42,18)--(110.58,18)--(111.42,19)--(111.58,19)--(112.42,20)--(113.58,20)--(114.42,19)--(114.58,19)--(115.42,18)--(120.58,18)--(121.42,19)--(126.58,19)--(127.42,18)--(130.58,18)--(131.42,19)--(131.58,19)--(132.42,20)--(147.58,20)--(148.42,19)--(148.58,19)--(149.42,18)--(149.58,18)--(150.42,17)--(153,17);
\node[left,text=redline,inner sep=1.4pt,font=\sffamily\scriptsize] at (0,19) {19};
\node[right,text=redline,inner sep=1.4pt,font=\sffamily\scriptsize] at (153,17) {19};
\draw[blueline,line width=.40pt] (0,20)--(19.58,20)--(20.42,19)--(20.58,19)--(21.42,18)--(22.58,18)--(23.42,19)--(23.58,19)--(24.42,20)--(33.58,20)--(34.42,21)--(46.58,21)--(47.42,20)--(47.58,20)--(48.42,19)--(50.58,19)--(51.42,18)--(52.58,18)--(53.42,19)--(53.58,19)--(54.42,20)--(54.58,20)--(55.42,21)--(60.58,21)--(61.42,20)--(80.58,20)--(81.42,21)--(81.58,21)--(82.42,22)--(84.58,22)--(85.42,23)--(85.58,23)--(86.42,24)--(97.58,24)--(98.42,23)--(98.58,23)--(99.42,22)--(99.58,22)--(100.42,21)--(100.58,21)--(101.42,20)--(101.58,20)--(102.42,19)--(102.58,19)--(103.42,18)--(103.58,18)--(104.42,17)--(104.58,17)--(105.42,16)--(107.58,16)--(108.42,15)--(108.58,15)--(109.42,14)--(124.58,14)--(125.42,15)--(125.58,15)--(126.42,16)--(128.58,16)--(129.42,17)--(131.58,17)--(132.42,18)--(132.58,18)--(133.42,19)--(146.58,19)--(147.42,18)--(147.58,18)--(148.42,17)--(148.58,17)--(149.42,16)--(153,16);
\node[left,text=blueline,inner sep=1.4pt,font=\sffamily\scriptsize] at (0,20) {20};
\node[right,text=blueline,inner sep=1.4pt,font=\sffamily\scriptsize] at (153,16) {20};
\draw[blueline,line width=.40pt] (0,21)--(20.58,21)--(21.42,20)--(21.58,20)--(22.42,19)--(22.58,19)--(23.42,18)--(23.58,18)--(24.42,17)--(24.58,17)--(25.42,16)--(25.58,16)--(26.42,15)--(26.58,15)--(27.42,14)--(28.58,14)--(29.42,15)--(38.58,15)--(39.42,14)--(39.58,14)--(40.42,13)--(40.58,13)--(41.42,12)--(41.58,12)--(42.42,11)--(42.58,11)--(43.42,10)--(46.58,10)--(47.42,9)--(57.58,9)--(58.42,8)--(58.58,8)--(59.42,7)--(59.58,7)--(60.42,6)--(60.58,6)--(61.42,5)--(84.58,5)--(85.42,6)--(85.58,6)--(86.42,7)--(88.58,7)--(89.42,8)--(89.58,8)--(90.42,9)--(102.58,9)--(103.42,10)--(107.58,10)--(108.42,11)--(111.58,11)--(112.42,12)--(115.58,12)--(116.42,13)--(125.58,13)--(126.42,14)--(126.58,14)--(127.42,15)--(129.58,15)--(130.42,16)--(132.58,16)--(133.42,17)--(133.58,17)--(134.42,18)--(145.58,18)--(146.42,17)--(146.58,17)--(147.42,16)--(147.58,16)--(148.42,15)--(153,15);
\node[left,text=blueline,inner sep=1.4pt,font=\sffamily\scriptsize] at (0,21) {21};
\node[right,text=blueline,inner sep=1.4pt,font=\sffamily\scriptsize] at (153,15) {21};
\draw[blueline,line width=.40pt] (0,22)--(21.58,22)--(22.42,21)--(22.58,21)--(23.42,20)--(23.58,20)--(24.42,19)--(24.58,19)--(25.42,18)--(25.58,18)--(26.42,17)--(26.58,17)--(27.42,16)--(27.58,16)--(28.42,15)--(28.58,15)--(29.42,14)--(29.58,14)--(30.42,13)--(30.58,13)--(31.42,12)--(31.58,12)--(32.42,11)--(32.58,11)--(33.42,10)--(33.58,10)--(34.42,9)--(34.58,9)--(35.42,8)--(41.58,8)--(42.42,7)--(52.58,7)--(53.42,6)--(53.58,6)--(54.42,5)--(54.58,5)--(55.42,4)--(55.58,4)--(56.42,3)--(88.58,3)--(89.42,4)--(93.58,4)--(94.42,5)--(95.58,5)--(96.42,4)--(113.58,4)--(114.42,5)--(117.58,5)--(118.42,6)--(118.58,6)--(119.42,7)--(119.58,7)--(120.42,8)--(120.58,8)--(121.42,9)--(121.58,9)--(122.42,10)--(128.58,10)--(129.42,11)--(129.58,11)--(130.42,12)--(132.58,12)--(133.42,13)--(135.58,13)--(136.42,14)--(136.58,14)--(137.42,15)--(142.58,15)--(143.42,14)--(153,14);
\node[left,text=blueline,inner sep=1.4pt,font=\sffamily\scriptsize] at (0,22) {22};
\node[right,text=blueline,inner sep=1.4pt,font=\sffamily\scriptsize] at (153,14) {22};
\draw[blueline,line width=.40pt] (0,23)--(31.58,23)--(32.42,22)--(32.58,22)--(33.42,21)--(33.58,21)--(34.42,20)--(34.58,20)--(35.42,19)--(35.58,19)--(36.42,18)--(43.58,18)--(44.42,17)--(44.58,17)--(45.42,16)--(47.58,16)--(48.42,15)--(51.58,15)--(52.42,14)--(64.58,14)--(65.42,13)--(67.58,13)--(68.42,12)--(70.58,12)--(71.42,13)--(71.58,13)--(72.42,14)--(77.58,14)--(78.42,13)--(81.58,13)--(82.42,12)--(82.58,12)--(83.42,11)--(83.58,11)--(84.42,10)--(86.58,10)--(87.42,9)--(87.58,9)--(88.42,8)--(88.58,8)--(89.42,7)--(90.58,7)--(91.42,8)--(98.58,8)--(99.42,7)--(110.58,7)--(111.42,8)--(114.58,8)--(115.42,9)--(118.58,9)--(119.42,8)--(119.58,8)--(120.42,7)--(121.58,7)--(122.42,8)--(122.58,8)--(123.42,9)--(129.58,9)--(130.42,10)--(130.58,10)--(131.42,11)--(133.58,11)--(134.42,12)--(136.58,12)--(137.42,13)--(137.58,13)--(138.42,14)--(141.58,14)--(142.42,13)--(153,13);
\node[left,text=blueline,inner sep=1.4pt,font=\sffamily\scriptsize] at (0,23) {23};
\node[right,text=blueline,inner sep=1.4pt,font=\sffamily\scriptsize] at (153,13) {23};
\draw[blueline,line width=.40pt] (0,24)--(35.58,24)--(36.42,23)--(36.58,23)--(37.42,22)--(47.58,22)--(48.42,21)--(48.58,21)--(49.42,20)--(51.58,20)--(52.42,19)--(52.58,19)--(53.42,18)--(53.58,18)--(54.42,17)--(54.58,17)--(55.42,16)--(55.58,16)--(56.42,15)--(68.58,15)--(69.42,14)--(69.58,14)--(70.42,13)--(70.58,13)--(71.42,12)--(71.58,12)--(72.42,11)--(72.58,11)--(73.42,10)--(73.58,10)--(74.42,9)--(77.58,9)--(78.42,8)--(78.58,8)--(79.42,7)--(83.58,7)--(84.42,6)--(84.58,6)--(85.42,5)--(87.58,5)--(88.42,4)--(88.58,4)--(89.42,3)--(89.58,3)--(90.42,2)--(117.58,2)--(118.42,3)--(121.58,3)--(122.42,4)--(124.58,4)--(125.42,5)--(125.58,5)--(126.42,6)--(132.58,6)--(133.42,7)--(133.58,7)--(134.42,8)--(134.58,8)--(135.42,9)--(135.58,9)--(136.42,10)--(136.58,10)--(137.42,11)--(137.58,11)--(138.42,12)--(138.58,12)--(139.42,13)--(140.58,13)--(141.42,12)--(153,12);
\node[left,text=blueline,inner sep=1.4pt,font=\sffamily\scriptsize] at (0,24) {24};
\node[right,text=blueline,inner sep=1.4pt,font=\sffamily\scriptsize] at (153,12) {24};
\draw[blueline,line width=.40pt] (0,25)--(25.58,25)--(26.42,26)--(26.58,26)--(27.42,27)--(31.58,27)--(32.42,28)--(32.58,28)--(33.42,29)--(35.58,29)--(36.42,30)--(36.58,30)--(37.42,31)--(37.58,31)--(38.42,32)--(38.58,32)--(39.42,33)--(39.58,33)--(40.42,34)--(43.58,34)--(44.42,35)--(112.58,35)--(113.42,34)--(117.58,34)--(118.42,33)--(118.58,33)--(119.42,32)--(119.58,32)--(120.42,31)--(120.58,31)--(121.42,30)--(121.58,30)--(122.42,29)--(122.58,29)--(123.42,28)--(123.58,28)--(124.42,27)--(124.58,27)--(125.42,26)--(125.58,26)--(126.42,25)--(126.58,25)--(127.42,24)--(127.58,24)--(128.42,23)--(128.58,23)--(129.42,22)--(129.58,22)--(130.42,21)--(130.58,21)--(131.42,20)--(131.58,20)--(132.42,19)--(132.58,19)--(133.42,18)--(133.58,18)--(134.42,17)--(134.58,17)--(135.42,16)--(135.58,16)--(136.42,15)--(136.58,15)--(137.42,14)--(137.58,14)--(138.42,13)--(138.58,13)--(139.42,12)--(139.58,12)--(140.42,11)--(153,11);
\node[left,text=blueline,inner sep=1.4pt,font=\sffamily\scriptsize] at (0,25) {25};
\node[right,text=blueline,inner sep=1.4pt,font=\sffamily\scriptsize] at (153,11) {25};
\draw[blueline,line width=.40pt] (0,26)--(24.58,26)--(25.42,27)--(25.58,27)--(26.42,28)--(30.58,28)--(31.42,29)--(32.58,29)--(33.42,28)--(43.58,28)--(44.42,27)--(55.58,27)--(56.42,26)--(56.58,26)--(57.42,25)--(59.58,25)--(60.42,24)--(63.58,24)--(64.42,23)--(75.58,23)--(76.42,24)--(76.58,24)--(77.42,25)--(77.58,25)--(78.42,26)--(78.58,26)--(79.42,27)--(79.58,27)--(80.42,28)--(80.58,28)--(81.42,29)--(104.58,29)--(105.42,28)--(105.58,28)--(106.42,27)--(108.58,27)--(109.42,26)--(109.58,26)--(110.42,25)--(117.58,25)--(118.42,24)--(121.58,24)--(122.42,23)--(122.58,23)--(123.42,22)--(123.58,22)--(124.42,21)--(128.58,21)--(129.42,20)--(129.58,20)--(130.42,19)--(130.58,19)--(131.42,18)--(131.58,18)--(132.42,17)--(132.58,17)--(133.42,16)--(133.58,16)--(134.42,15)--(134.58,15)--(135.42,14)--(135.58,14)--(136.42,13)--(136.58,13)--(137.42,12)--(137.58,12)--(138.42,11)--(138.58,11)--(139.42,10)--(153,10);
\node[left,text=blueline,inner sep=1.4pt,font=\sffamily\scriptsize] at (0,26) {26};
\node[right,text=blueline,inner sep=1.4pt,font=\sffamily\scriptsize] at (153,10) {26};
\draw[redline,line width=.65pt] (0,27)--(23.58,27)--(24.42,28)--(24.58,28)--(25.42,29)--(29.58,29)--(30.42,30)--(35.58,30)--(36.42,29)--(46.58,29)--(47.42,28)--(58.58,28)--(59.42,27)--(66.58,27)--(67.42,26)--(72.58,26)--(73.42,27)--(73.58,27)--(74.42,28)--(75.58,28)--(76.42,27)--(76.58,27)--(77.42,26)--(77.58,26)--(78.42,25)--(81.58,25)--(82.42,26)--(82.58,26)--(83.42,27)--(102.58,27)--(103.42,26)--(103.58,26)--(104.42,25)--(106.58,25)--(107.42,24)--(107.58,24)--(108.42,23)--(108.58,23)--(109.42,22)--(109.58,22)--(110.42,21)--(110.58,21)--(111.42,20)--(111.58,20)--(112.42,19)--(112.58,19)--(113.42,18)--(113.58,18)--(114.42,17)--(121.58,17)--(122.42,18)--(125.58,18)--(126.42,17)--(128.58,17)--(129.42,16)--(129.58,16)--(130.42,15)--(130.58,15)--(131.42,14)--(131.58,14)--(132.42,13)--(132.58,13)--(133.42,12)--(133.58,12)--(134.42,11)--(136.58,11)--(137.42,10)--(137.58,10)--(138.42,9)--(153,9);
\node[left,text=redline,inner sep=1.4pt,font=\sffamily\scriptsize] at (0,27) {27};
\node[right,text=redline,inner sep=1.4pt,font=\sffamily\scriptsize] at (153,9) {27};
\draw[redline,line width=.65pt] (0,28)--(23.58,28)--(24.42,27)--(24.58,27)--(25.42,26)--(25.58,26)--(26.42,25)--(36.58,25)--(37.42,24)--(37.58,24)--(38.42,23)--(48.58,23)--(49.42,22)--(49.58,22)--(50.42,21)--(52.58,21)--(53.42,20)--(53.58,20)--(54.42,19)--(54.58,19)--(55.42,18)--(55.58,18)--(56.42,17)--(56.58,17)--(57.42,16)--(69.58,16)--(70.42,15)--(70.58,15)--(71.42,14)--(71.58,14)--(72.42,13)--(72.58,13)--(73.42,12)--(73.58,12)--(74.42,11)--(74.58,11)--(75.42,10)--(78.58,10)--(79.42,9)--(79.58,9)--(80.42,8)--(84.58,8)--(85.42,7)--(85.58,7)--(86.42,6)--(91.58,6)--(92.42,7)--(97.58,7)--(98.42,6)--(111.58,6)--(112.42,7)--(115.58,7)--(116.42,8)--(117.58,8)--(118.42,7)--(118.58,7)--(119.42,6)--(122.58,6)--(123.42,7)--(123.58,7)--(124.42,8)--(130.58,8)--(131.42,9)--(131.58,9)--(132.42,10)--(135.58,10)--(136.42,9)--(136.58,9)--(137.42,8)--(153,8);
\node[left,text=redline,inner sep=1.4pt,font=\sffamily\scriptsize] at (0,28) {28};
\node[right,text=redline,inner sep=1.4pt,font=\sffamily\scriptsize] at (153,8) {28};
\draw[blueline,line width=.40pt] (0,29)--(24.58,29)--(25.42,28)--(25.58,28)--(26.42,27)--(26.58,27)--(27.42,26)--(37.58,26)--(38.42,25)--(38.58,25)--(39.42,24)--(49.58,24)--(50.42,23)--(50.58,23)--(51.42,22)--(53.58,22)--(54.42,21)--(54.58,21)--(55.42,20)--(55.58,20)--(56.42,19)--(56.58,19)--(57.42,18)--(57.58,18)--(58.42,17)--(73.58,17)--(74.42,16)--(74.58,16)--(75.42,15)--(78.58,15)--(79.42,14)--(82.58,14)--(83.42,13)--(83.58,13)--(84.42,12)--(84.58,12)--(85.42,11)--(87.58,11)--(88.42,10)--(88.58,10)--(89.42,9)--(89.58,9)--(90.42,8)--(90.58,8)--(91.42,7)--(91.58,7)--(92.42,6)--(92.58,6)--(93.42,5)--(93.58,5)--(94.42,4)--(94.58,4)--(95.42,3)--(116.58,3)--(117.42,4)--(120.58,4)--(121.42,5)--(123.58,5)--(124.42,6)--(124.58,6)--(125.42,7)--(131.58,7)--(132.42,8)--(132.58,8)--(133.42,9)--(134.58,9)--(135.42,8)--(135.58,8)--(136.42,7)--(153,7);
\node[left,text=blueline,inner sep=1.4pt,font=\sffamily\scriptsize] at (0,29) {29};
\node[right,text=blueline,inner sep=1.4pt,font=\sffamily\scriptsize] at (153,7) {29};
\draw[blueline,line width=.40pt] (0,30)--(29.58,30)--(30.42,29)--(30.58,29)--(31.42,28)--(31.58,28)--(32.42,27)--(42.58,27)--(43.42,26)--(54.58,26)--(55.42,25)--(55.58,25)--(56.42,24)--(58.58,24)--(59.42,23)--(62.58,23)--(63.42,22)--(78.58,22)--(79.42,23)--(79.58,23)--(80.42,24)--(82.58,24)--(83.42,25)--(83.58,25)--(84.42,26)--(101.58,26)--(102.42,25)--(102.58,25)--(103.42,24)--(105.58,24)--(106.42,23)--(106.58,23)--(107.42,22)--(107.58,22)--(108.42,21)--(108.58,21)--(109.42,20)--(109.58,20)--(110.42,19)--(110.58,19)--(111.42,18)--(111.58,18)--(112.42,17)--(112.58,17)--(113.42,16)--(122.58,16)--(123.42,17)--(124.58,17)--(125.42,16)--(125.58,16)--(126.42,15)--(126.58,15)--(127.42,14)--(127.58,14)--(128.42,13)--(128.58,13)--(129.42,12)--(129.58,12)--(130.42,11)--(130.58,11)--(131.42,10)--(131.58,10)--(132.42,9)--(132.58,9)--(133.42,8)--(133.58,8)--(134.42,7)--(134.58,7)--(135.42,6)--(153,6);
\node[left,text=blueline,inner sep=1.4pt,font=\sffamily\scriptsize] at (0,30) {30};
\node[right,text=blueline,inner sep=1.4pt,font=\sffamily\scriptsize] at (153,6) {30};
\draw[blueline,line width=.40pt] (0,31)--(36.58,31)--(37.42,30)--(47.58,30)--(48.42,29)--(59.58,29)--(60.42,28)--(67.58,28)--(68.42,27)--(71.58,27)--(72.42,28)--(72.58,28)--(73.42,29)--(76.58,29)--(77.42,28)--(77.58,28)--(78.42,27)--(78.58,27)--(79.42,26)--(80.58,26)--(81.42,27)--(81.58,27)--(82.42,28)--(103.58,28)--(104.42,27)--(104.58,27)--(105.42,26)--(107.58,26)--(108.42,25)--(108.58,25)--(109.42,24)--(112.58,24)--(113.42,23)--(116.58,23)--(117.42,22)--(117.58,22)--(118.42,21)--(118.58,21)--(119.42,20)--(119.58,20)--(120.42,19)--(120.58,19)--(121.42,18)--(121.58,18)--(122.42,17)--(122.58,17)--(123.42,16)--(123.58,16)--(124.42,15)--(124.58,15)--(125.42,14)--(125.58,14)--(126.42,13)--(126.58,13)--(127.42,12)--(127.58,12)--(128.42,11)--(128.58,11)--(129.42,10)--(129.58,10)--(130.42,9)--(130.58,9)--(131.42,8)--(131.58,8)--(132.42,7)--(132.58,7)--(133.42,6)--(133.58,6)--(134.42,5)--(153,5);
\node[left,text=blueline,inner sep=1.4pt,font=\sffamily\scriptsize] at (0,31) {31};
\node[right,text=blueline,inner sep=1.4pt,font=\sffamily\scriptsize] at (153,5) {31};
\draw[blueline,line width=.40pt] (0,32)--(37.58,32)--(38.42,31)--(48.58,31)--(49.42,30)--(60.58,30)--(61.42,29)--(68.58,29)--(69.42,28)--(70.58,28)--(71.42,29)--(71.58,29)--(72.42,30)--(77.58,30)--(78.42,29)--(78.58,29)--(79.42,28)--(79.58,28)--(80.42,27)--(80.58,27)--(81.42,26)--(81.58,26)--(82.42,25)--(82.58,25)--(83.42,24)--(83.58,24)--(84.42,23)--(84.58,23)--(85.42,22)--(86.58,22)--(87.42,23)--(96.58,23)--(97.42,22)--(97.58,22)--(98.42,21)--(98.58,21)--(99.42,20)--(99.58,20)--(100.42,19)--(100.58,19)--(101.42,18)--(101.58,18)--(102.42,17)--(102.58,17)--(103.42,16)--(103.58,16)--(104.42,15)--(106.58,15)--(107.42,14)--(107.58,14)--(108.42,13)--(115.58,13)--(116.42,12)--(116.58,12)--(117.42,11)--(120.58,11)--(121.42,10)--(121.58,10)--(122.42,9)--(122.58,9)--(123.42,8)--(123.58,8)--(124.42,7)--(124.58,7)--(125.42,6)--(125.58,6)--(126.42,5)--(126.58,5)--(127.42,4)--(153,4);
\node[left,text=blueline,inner sep=1.4pt,font=\sffamily\scriptsize] at (0,32) {32};
\node[right,text=blueline,inner sep=1.4pt,font=\sffamily\scriptsize] at (153,4) {32};
\draw[blueline,line width=.40pt] (0,33)--(38.58,33)--(39.42,32)--(49.58,32)--(50.42,31)--(61.58,31)--(62.42,30)--(69.58,30)--(70.42,29)--(70.58,29)--(71.42,28)--(71.58,28)--(72.42,27)--(72.58,27)--(73.42,26)--(73.58,26)--(74.42,25)--(74.58,25)--(75.42,24)--(75.58,24)--(76.42,23)--(78.58,23)--(79.42,22)--(79.58,22)--(80.42,21)--(80.58,21)--(81.42,20)--(83.58,20)--(84.42,19)--(84.58,19)--(85.42,18)--(85.58,18)--(86.42,17)--(86.58,17)--(87.42,16)--(87.58,16)--(88.42,15)--(91.58,15)--(92.42,14)--(92.58,14)--(93.42,13)--(93.58,13)--(94.42,12)--(96.58,12)--(97.42,11)--(97.58,11)--(98.42,10)--(102.58,10)--(103.42,9)--(103.58,9)--(104.42,8)--(109.58,8)--(110.42,9)--(113.58,9)--(114.42,10)--(119.58,10)--(120.42,9)--(120.58,9)--(121.42,8)--(121.58,8)--(122.42,7)--(122.58,7)--(123.42,6)--(123.58,6)--(124.42,5)--(124.58,5)--(125.42,4)--(125.58,4)--(126.42,3)--(153,3);
\node[left,text=blueline,inner sep=1.4pt,font=\sffamily\scriptsize] at (0,33) {33};
\node[right,text=blueline,inner sep=1.4pt,font=\sffamily\scriptsize] at (153,3) {33};
\draw[redline,line width=.65pt] (0,34)--(39.58,34)--(40.42,33)--(50.58,33)--(51.42,32)--(62.58,32)--(63.42,31)--(70.58,31)--(71.42,30)--(71.58,30)--(72.42,29)--(72.58,29)--(73.42,28)--(73.58,28)--(74.42,27)--(74.58,27)--(75.42,26)--(75.58,26)--(76.42,25)--(76.58,25)--(77.42,24)--(79.58,24)--(80.42,23)--(80.58,23)--(81.42,22)--(81.58,22)--(82.42,21)--(87.58,21)--(88.42,22)--(95.58,22)--(96.42,21)--(96.58,21)--(97.42,20)--(97.58,20)--(98.42,19)--(98.58,19)--(99.42,18)--(99.58,18)--(100.42,17)--(100.58,17)--(101.42,16)--(101.58,16)--(102.42,15)--(102.58,15)--(103.42,14)--(105.58,14)--(106.42,13)--(106.58,13)--(107.42,12)--(111.58,12)--(112.42,11)--(112.58,11)--(113.42,10)--(113.58,10)--(114.42,9)--(114.58,9)--(115.42,8)--(115.58,8)--(116.42,7)--(116.58,7)--(117.42,6)--(117.58,6)--(118.42,5)--(120.58,5)--(121.42,4)--(121.58,4)--(122.42,3)--(122.58,3)--(123.42,2)--(153,2);
\node[left,text=redline,inner sep=1.4pt,font=\sffamily\scriptsize] at (0,34) {34};
\node[right,text=redline,inner sep=1.4pt,font=\sffamily\scriptsize] at (153,2) {34};
\draw[blueline,line width=.40pt] (0,35)--(43.58,35)--(44.42,34)--(54.58,34)--(55.42,33)--(66.58,33)--(67.42,32)--(74.58,32)--(75.42,31)--(78.58,31)--(79.42,30)--(79.58,30)--(80.42,29)--(80.58,29)--(81.42,28)--(81.58,28)--(82.42,27)--(82.58,27)--(83.42,26)--(83.58,26)--(84.42,25)--(84.58,25)--(85.42,24)--(85.58,24)--(86.42,23)--(86.58,23)--(87.42,22)--(87.58,22)--(88.42,21)--(88.58,21)--(89.42,20)--(89.58,20)--(90.42,19)--(90.58,19)--(91.42,18)--(91.58,18)--(92.42,17)--(92.58,17)--(93.42,16)--(96.58,16)--(97.42,15)--(97.58,15)--(98.42,14)--(98.58,14)--(99.42,13)--(101.58,13)--(102.42,12)--(102.58,12)--(103.42,11)--(107.58,11)--(108.42,10)--(108.58,10)--(109.42,9)--(109.58,9)--(110.42,8)--(110.58,8)--(111.42,7)--(111.58,7)--(112.42,6)--(112.58,6)--(113.42,5)--(113.58,5)--(114.42,4)--(116.58,4)--(117.42,3)--(117.58,3)--(118.42,2)--(118.58,2)--(119.42,1)--(153,1);
\node[left,text=blueline,inner sep=1.4pt,font=\sffamily\scriptsize] at (0,35) {35};
\node[right,text=blueline,inner sep=1.4pt,font=\sffamily\scriptsize] at (153,1) {35};
\draw[redline,line width=.65pt] (0,0) rectangle (153,36);
\end{tikzpicture}%
}
\caption{The red frame represents pseudoline \(36\).
All \(44\) triangles are shaded and listed below. The three with
a side on the frame are red.}
\label{fig:projective}
\end{figure}

\begin{center}
\small
\renewcommand{\arraystretch}{1.12}
\setlength{\tabcolsep}{3.8pt}
\begin{tabular}{@{}l@{\quad}*{7}{l}@{}}
\toprule
\textcolor{redline}{Red (9)} & $(5,6,36)$ & $(5,11,18)$ & $(5,27,34)$ & $(6,11,28)$ & $(6,19,34)$ & $(11,19,27)$ & $(18,19,36)$\\
 & $(18,28,34)$ & $(27,28,36)$ &  &  &  &  & \\
\midrule
\textcolor{blueline}{Blue (35)} & $(1,2,10)$ & $(1,7,35)$ & $(1,23,24)$ & $(2,3,25)$ & $(2,4,8)$ & $(2,7,9)$ & $(3,4,7)$\\
 & $(3,15,16)$ & $(4,9,26)$ & $(4,14,29)$ & $(4,32,33)$ & $(7,8,25)$ & $(7,14,20)$ & $(8,9,22)$\\
 & $(8,14,23)$ & $(8,15,29)$ & $(9,10,12)$ & $(9,20,24)$ & $(10,13,23)$ & $(12,13,31)$ & $(12,21,22)$\\
 & $(13,15,30)$ & $(14,15,26)$ & $(14,30,31)$ & $(15,20,21)$ & $(16,17,21)$ & $(16,24,25)$ & $(17,22,29)$\\
 & $(17,33,35)$ & $(20,32,35)$ & $(21,23,29)$ & $(22,23,33)$ & $(24,29,30)$ & $(25,26,30)$ & $(26,31,32)$\\
\bottomrule
\end{tabular}
\end{center}

\clearpage
\section*{Acknowledgements and AI disclosure}

The author thanks Alexander Polyanskii for introducing the Euclidean version of the problem to the author back in 2019. The author is grateful to Stefan Felsner for valuable discussions and for sharing the distance argument that he and
Sarah Sp\"onemann found in 2013. The author also thanks Hadi Zamani and
P\'eter \'Agoston for discussion of this problem at KAMAK~2026.

OpenAI Codex was used to find both counterexamples, to check the
constructions computationally and to help prepare the manuscript.

\bibliographystyle{amsplain}
\bibliography{references}
\end{document}